\documentclass[11pt, a4paper, oneside, reqno]{amsart}
\usepackage{makros}
\usepackage{graphicx}
\usepackage{amssymb,amsfonts,amsmath,amsthm}
\usepackage{stmaryrd,hyperref,yhmath}
\usepackage{diagbox}
\allowdisplaybreaks
\numberwithin{equation}{section}

\usepackage{caption}
\makeatletter\renewcommand{\subsection}{\@startsection{subsection}{2}{\z@}{-3.25ex\@plus -1ex \@minus -.2ex}{1ex}{\normalfont\normalsize\bfseries}}\makeatother

\begin{document}

\begin{abstract}
 We study  a model for phase separation in a discrete medium with nonlocal diffusive coupling. Our main focus is on stable steady states with a single interface. Starting from existence and uniqueness results for these profiles, we describe the transition from sharp to diffusive interfaces and the emergence of multiple coexisting spatially irregular steady states with a stable mixed phase around the interface.
\end{abstract}
\maketitle

\section{Introduction}

The emergence of fronts and interfaces are a key phenomenon in bistable systems with a diffusive spatial interaction and appear in a variety of applications ranging from  biology, neuroscience, chemistry to  economy and opinion models.
 In several application contexts the underlying medium is actually discrete, such as e.g. neuronal tissue, which can be described not only by spatially continuous neural field models \cite{EM1993} but also  by spatially extended systems of coupled neurons. Hence, it is important to understand the specific properties of such discrete models compared to their spatially continuous counterparts \cite{CM-PS98,HMS-SV20}. Discrete models in space and/or time arise also naturally from discretizations of PDE models. In this case, discrepancies should be on the scale of the discretization error. Anyhow, they can induce qualitative changes
as for example propagation pinning \cite{EN93,F1998} and the properties of PDE solutions and solutions of corresponding discretized system have been studied extensively \cite{BCC2003,EvV05}. Further features of scalar parabolic PDE include knowledge of Lyapunov functions and zero numbers, see e.g. \cite{FS03}, these have been observed in some special ODE systems, that could be nearest-neighbor discretizations, see e.g.  \cite{Fusco_Oliva_1988, MALLETPARET1996385}, but do not hold in general.
 Another important feature of many applied systems is the presence of nonlocal coupling. It plays a central role in neural field models \cite{C2005}; and \cite{ST2019} extends known results for spots, spikes, and fronts, in locally coupled systems to nonlocal coupling in continuous media.
The combination of nonlocal coupling and discrete media is known to give rise to new dynamical phenomena that are genuinely distinct from those in continuous media with diffusive coupling. In discrete oscillatory media with nonlocal coupling  one can observe self-organized patterns of coherent and incoherent motion, so called chimera states \cite{Ome2018}. Such states are characterized by the appearance of large differences and sometimes even qualitatively different dynamical behavior of neighboring units, which should not appear in discrete approximations of PDEs.
States with spatio-temporal incoherence have been reported in \cite{LC2001}
for similar models of discrete neuronal populations with nonlocal coupling.

Here, we study a model of a bistable discrete medium that is discrete in time. Analyzing the front solutions of this system, we  find 
regimes that are qualitatively similar to their spatially continuous counterparts, as well as sharp interfaces and the emergence of multiple coexisting spatially incoherent steady states with a stable mixed phase around the interface.
Similar phenomena have been observed numerically in a system of logistic maps with non-local coupling, where \cite{OMHS2011} reported a dynamical bifurcation scenario for a coherence-incoherence transition which starts with the appearance of narrow layers of incoherence occupying eventually the whole space.
A complex bifurcation scenario  with the onset of multistability and hysteresis has also been studied in \cite{NM2010,WOL2012} for a Turing instability in a network system with diffusive coupling.

In this paper, we study a simple system which is discrete in space and time, locally bistable and has nonlocal coupling. The spatial setting is $\J$, where we let $\J = \Z$ or $\J = \Z+\tfrac12$. We define the dynamic iteration  $u^{(n)} \in \ell^{\infty}(\J, \R)$  of a given profile at time $n \in \N_0$. The dynamics of our interest then is
\begin{align}
\label{eq:dynamic}
	u^{(n+1)} = \F(u^{(n)})
\end{align}
with
\begin{align}
\label{eq:definition of F}
	\F(u) := (1-\ka)f(u) + \ka \, a * f(u),
\end{align}
where $f: \R \to \R$ is a bistable nonlinearity, $\F$ and $f$ operate component-wise, $\ka \in (0,1]$ is a coupling  parameter that balances the local and global terms and $a: \Z \to \R$ is a discrete convolution kernel, i.e.,
\begin{align*}
    \F(u)_j := (1-\ka)f(u_j) + \ka \, \big( a * f(u) \big)_j\,, \quad \big(a * f(u)\big)_j := \sum_{i \in \Z} a_i f(u_{j-i}), \quad j \in \J.
\end{align*}
Assumptions on $f$ and $a$ are provided below. Note that the dynamics is discrete in both, time and space. We are particular interested in fixed points
\begin{align}
\label{eq:fixed point}
	u = \F(u)
\end{align}
and their dynamical stability. \\

Our main motivation to study this model is its simplicity in the combination of a bistable nonlinearity and nonlocal diffusive coupling. It does not appear as the discretization of some parabolic scalar PDE, but some similar features do appear as well as many others. We can identify a catalog of  phenomena:
\begin{enumerate}
    \item Pure phases with sharp interfaces, which can be even discontinuous.
    \item Pure phases with mixed-phase regions localized around the interfaces.
    \item Mixed phases, sometimes  with regions of pure phases.
\end{enumerate}
These different types are illustrated numerically in Figure \ref{fig:random data}, the behavior depends strongly on the size $R$ of the support of $a$ as well as the coupling strength $\ka$. A very detailed, rigorous study is possible for monotone single-interfaces, which form an important building block in the general behavior.
We will be able to give detailed descriptions in a continuum limit with $a_0 \to 0$, a suitable anti-continuum limit $\ka \to 0$ and for a special class of piecewise linear nonlinearities.

\subsection{Assumptions and Main Results}

We restrict ourselves to the following assumptions on the nonlinearity $f$ and the kernel $a$.

\begin{assumption}
\label{as:function} The function $f: \R \to \R$
\begin{enumerate}
\item[1.] is odd, increasing and strictly convex-concave, where the latter means that $f$ is strictly convex on $(-\infty, 0]$ and strictly concave on $[0,+\infty)$.
\item[2.] is twice continuously differentiable.
\item[3.] has two hyperbolic stable fixed points at $\pm 1$ and a hyperbolic unstable fixed point at $0$ but no other fixed points.
\end{enumerate}
\end{assumption}

\begin{assumption}
\label{as:kernel} The convolution kernel $a: \Z \to \R$ is nonnegative, even and unimodal, i.e.
\begin{align*}
	a_{i-1} \geq a_i = a_{-i} \geq 0 \quad \forall i \geq 1
\end{align*}
Moreover, $a$ has finite support and is normalized by
\begin{align*}
	R := \max\{i > 0: a_i \neq 0\} \in \N \qquad \text{and} \qquad \sum_{i = -R}^R a_i = 1
\end{align*}
Note that this implies $a_1 > 0$.
\end{assumption}

\begin{figure*}[h]
\centering
\includegraphics[scale=0.8]{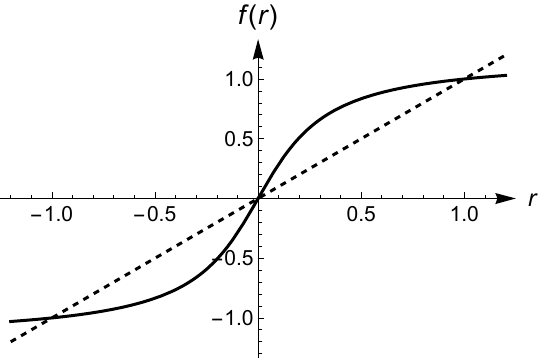}
\caption{Nonlinearity $f_4$ from \eqref{eq:fc and aR}.}
\label{fig:f4}
\end{figure*}

The function $\F$ in \eqref{eq:definition of F} can be alternatively written as
\begin{align*}
	\F(u) = b*f(u),
\end{align*}
where the kernel $b: \Z \to \R$ defined by
\begin{align*}
	b_i := (1-\kappa)\delta_0 + \kappa a_i, \quad \delta_0 := \begin{cases}
	1, \quad &i=0,\\
	0 & i\neq 0,
	\end{cases}
\end{align*}
also fulfills Assumption \ref{as:kernel}. We assume that the nonlinearity $f$ and the kernel $a$ are arbitrary but fixed throughout this paper unless we state otherwise. This implies that the parameter $R$, which denotes the support of the kernel, is fixed too. Typical families of examples are
\begin{align}
\label{eq:fc and aR}
	f_c(r) = \frac{\arctan(cr)}{\arctan(c)}, \qquad a^{(R)}_j = \begin{cases} \frac{1}{2R+1}, \quad &|j| \leq R, \\
	0, &|j| > R,
	\end{cases}
\end{align}
see Figure \ref{fig:f4} for an instance of $f$.

\begin{figure}[h]
\centering
\begin{minipage}{0.3\textwidth}
    \includegraphics[width=\linewidth]{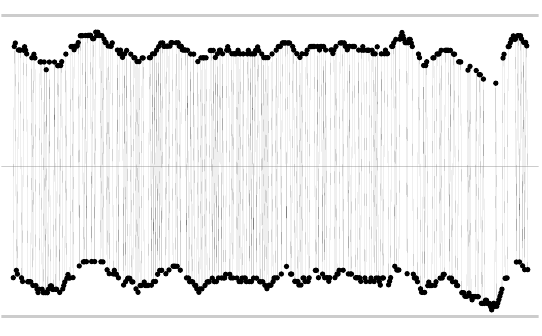}
\end{minipage}%
\begin{minipage}{0.05\textwidth}
    \mbox{}
\end{minipage}%
\begin{minipage}{0.3\textwidth}
    \includegraphics[width=\linewidth]{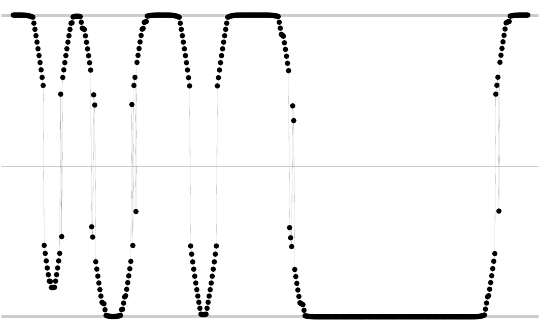}
\end{minipage}%
\begin{minipage}{0.05\textwidth}
    \mbox{}
\end{minipage}%
\begin{minipage}{0.3\textwidth}
    \includegraphics[width=\linewidth]{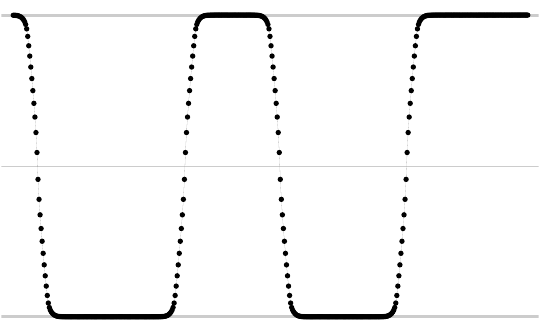}
\end{minipage}
\begin{minipage}{0.3\textwidth}
    \includegraphics[width=\linewidth]{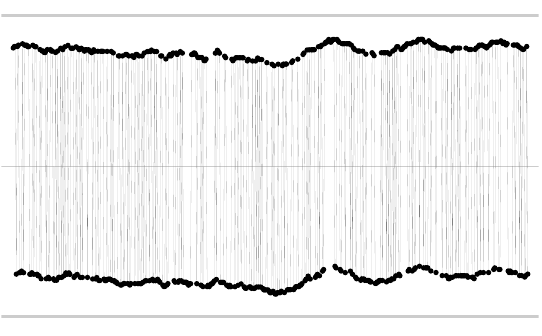}
\end{minipage}%
\begin{minipage}{0.05\textwidth}
    \mbox{}
\end{minipage}%
\begin{minipage}{0.3\textwidth}
    \includegraphics[width=\linewidth]{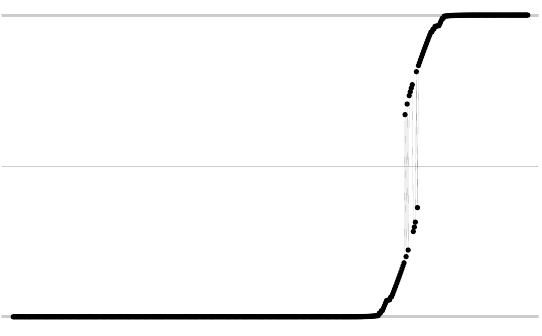}
\end{minipage}%
\begin{minipage}{0.05\textwidth}
    \mbox{}
\end{minipage}%
\begin{minipage}{0.3\textwidth}
    \includegraphics[width=\linewidth]{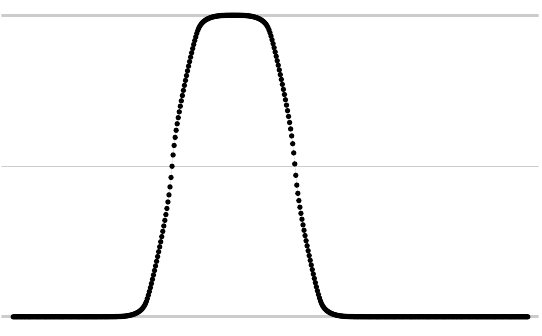}
\end{minipage}
\begin{minipage}{0.3\textwidth}
    \includegraphics[width=\linewidth]{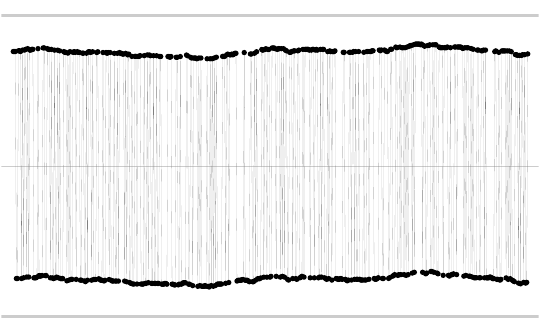}
\end{minipage}%
\begin{minipage}{0.05\textwidth}
    \mbox{}
\end{minipage}%
\begin{minipage}{0.3\textwidth}
    \includegraphics[width=\linewidth]{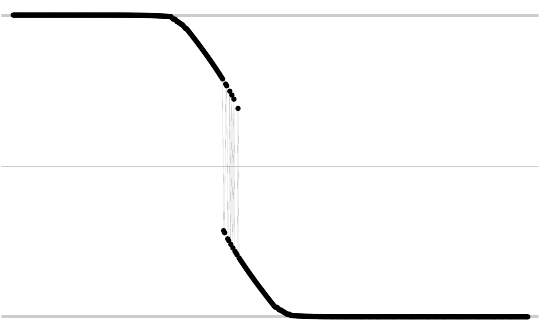}
\end{minipage}%
\begin{minipage}{0.05\textwidth}
    \mbox{}
\end{minipage}%
\begin{minipage}{0.3\textwidth}
    \includegraphics[width=\linewidth]{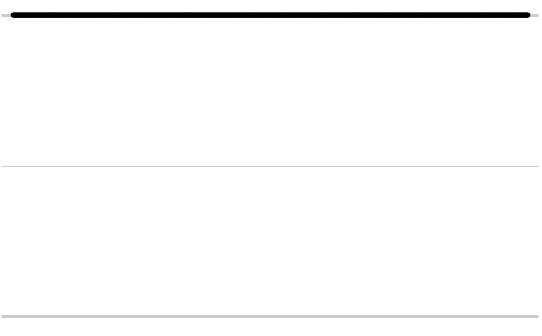}
\end{minipage}%
\caption{Lattice data and interpolating lines of typical steady states of \eqref{eq:dynamic} computed as $\omega$-limit of $500$ random initial data with the nonlinearity $f_4$ and the kernel $a^{(R)}$ from \eqref{eq:fc and aR}. Top row $R=10$, middle row $R=25$, bottom row $R=50$ and left column $\ka=0.2$, middle column $\ka = 0.4$, right column $\ka = 0.8$.}
\label{fig:random data}
\end{figure}

Figure \ref{fig:random data} illustrates some fixed points $u = \F(u)$ for different values of the coupling strength $\ka$ and coupling distance $R$.

The main findings can be summarized as follows. The full statements are in
Theorem \ref{th:Uniqueness result}, Corollary \ref{cor:oddstab}, Proposition \ref{prop:off stable}, Theorem \ref{thm:anticont} and Proposition \ref{prop:non-uniqueness single interface}.

\begin{result*}
    \begin{enumerate}
        \item \underline{\textit{Existence and uniqueness of odd fronts:}} For all $\kappa \in (0,1]$, there exists a unique nontrivial, odd and monotone fixed point of \eqref{eq:fixed point}.
        \item \underline{\textit{Stability of fronts:}} The front is stable under small odd  perturbations for any $\kappa$. In the offsite case  $\J := \Z+\tfrac12$, the front is stable under general small perturbations in $\ell^{\infty}$ for $\kappa$ small enough.
        \item \underline{\textit{Anti-continuum limit:}} For small $\kappa$, we can find stable steady states that correspond to an anti-continuum limit $\bar{u}$ with
        $\bar{u}_j \in \{-1, 1 \}$ for all $j \in \J$.
        \item \underline{\textit{Multi-stability through phase switches:}} For suitable convolution kernels $a$ and $\kappa$ small enough, there exist stable, non-monotone fixed points, that are close to the monotone fixed point except at a single lattice site.
    \end{enumerate}
\end{result*}

\subsection{Plan of paper}

In Section \ref{sec:Odd single-interface profiles}, we consider odd single-interface profiles $u$ and prove that all such profiles converge to a unique steady state that is independent of the initial data and depends only on the special choices for $\ka, a$ and $f$. In Section \ref{sec:Multi stability in various settings} we show that there exist many (stable) steady states that derive from the odd single-interface solutions by isolated modifications. There, we concentrate in Subsection \ref{subsec:Anti-continuum limit}, \ref{subsec:Continuous setting}, \ref{subsec:Continuum limit} on the anti-continuum limit ($\ka \to 0$), spatially continuous setting ($u \in \mathsf{L}^\infty$) and continuum limit ($a_0 \to 0$), respectively. In Section \ref{sec:Explicit bifurcation analysis for a piecewise linear functions} we provide some explicit calculations in the case of a piecewise linear function $f$.

\subsection*{Acknowledgments}

The work presented in this paper builds on an earlier draft of the first author, written before his  unexpected death  on July 21, 2024. We would like to dedicate this paper to the memory of our good friend Michael Herrmann.

This work was partially supported by the   EPSRC Centre for Doctoral Training in Statistical Applied Mathematics at Bath (SAMBa) under grant number EP/S022945/1.

\subsection*{AI Statement}

No AI tools were used during the research and the writing of this paper.

\section{Odd and monotone single-interface profiles}
\label{sec:Odd single-interface profiles}

\subsection{Notations}

\begin{figure}[h]
\centering
\includegraphics[scale=0.8]{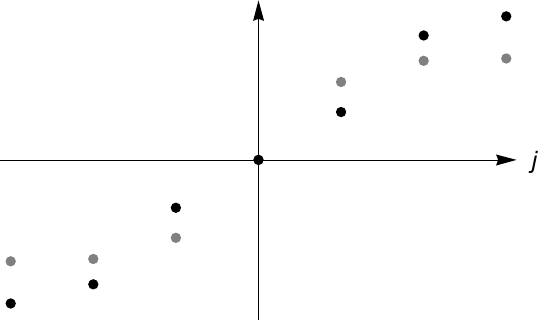}
\caption{Profiles $u \in \M$ (black) and $\F(u) \in \M$ (gray) with $\ka = 0.1$ and kernel $a^{(3)}$ and nonlinearity $f_4$ from \eqref{eq:fc and aR}. In particular, $u \notin \Mu \cup \Mo$.}
\label{fig:no sub no super}
\end{figure}

We are particular interested in some special odd profiles that will be defined below. For spatially discrete profiles there exists two different approaches to define oddness. We therefore write $u = (u_j)_{j \in \J}$ and distinguish between the two index sets
\begin{align*}
	\J := \Z \quad \textit{(onsite setting)}, \qquad \J := \Z+\tfrac12 \quad \textit{(offsite setting)}.
\end{align*}
Note that we often refer to indices $j \geq 0$ that is $j \in \{0,1,2,...\}$ or $j \in \{\frac12, \frac32, \frac52, ...\}$ depending on the setting. \\
Regardless of the underlying setting, we call a profile $u$ \textit{odd} if it satisfies
\begin{align*}
	u_j = -u_{-j} \quad \forall j,
\end{align*}
\textit{nondecreasing} if
\begin{align*}
	u_{j+1} \geq u_j \quad \forall j,
\end{align*}
\textit{sign-consistent} if
\begin{align*}
	\sgn(u_j) \in \{0, \,\sgn(j)\} \quad \forall j,
\end{align*}
and \textit{nontrivial} if $u \not \equiv 0$.
We further denote
\begin{align*}
	\M &:= \{ u \in \ell^{\infty}(\J,\R) : \, u \,\, \text{is odd and nondecreasing} \}
\end{align*}
Therefore, the set $\M$ contains special odd single-interface profiles, in particular those that increase monotonically. The theory for decreasing profiles is complete analogous. We observe $0 \in \M$ and that any element of $\M$ is sign-consistent.  \\
On $\M$, we define the order relation $\cgeq$ by
\begin{align}
\label{eq:def order}
	u \cgeq \tilde{u} \quad :\Leftrightarrow \quad |u_j| \geq |\tilde{u}_j| \quad \forall j.
\end{align}
An analogous definition to \eqref{eq:def order} is
\begin{align*}
	u \cgeq \tilde{u} \quad :\Leftrightarrow \quad u_j \geq \tilde{u}_j \quad \forall j \geq 0.
\end{align*}
Finally, we distinguish between two subsets of $\M$, namely
\begin{align*}
	\Mu := \{\text{subsolutions } \uu \in \M \}, \qquad \Mo := \{\text{supersolutions } \uo \in \M \}
\end{align*}
where $u$ is called \textit{subsolution} resp. \textit{supersolution} if
\begin{align*}
	\F(u) \cgeq u \quad \text{ resp. } \quad \F(u) \cleq u.
\end{align*}
Notice that any solution $u \in \M$ to the fixed point problem \eqref{eq:fixed point} is both sub- and supersolution and that the piecewise constant profile $c \, \text{sgn}$ belongs to $\Mo$ provided that $c \geq 1$. There are profiles in $\M$ that are neither sub- nor supersolutions, see e.g. Figure \ref{fig:no sub no super}.

The plan is as follows: We prove in the Subsection \ref{subsec:Existence and uniquness result} that---in both settings---there exists a unique solution $u_{\text{fix}}$ to the fixed point problem $u = \F(u)$ within the class $\M$. This profile $u_{\text{fix}}$ is \textit{unique} in the following sense: For every parameter $\kappa \in (0,1]$ there exists exactly one solution $u \in \M$ to $u = \F(u)$ besides the trivial solution $u \equiv 0$. This solution depends naturally on the nonlinearity $f$ and the kernel $a$, but we recall that these quantities are fixed. Then, we show that a wide class of  nontrivial, odd and sign-consistent---but not necessarily nondecreasing---initial data converge to $u_{\text{fix}}$ and provide some more properties about $u_{\text{fix}}$. In Subsection \ref{subsec:Stability discussion}, we finally discuss the stability of $u_{\text{fix}}$ and see that this may vary depending on whether the setting is onsite or offsite. \\
But before, we show a general result about the form of steady states.

\subsection{General bounds}

\begin{lemma}
\label{le:u is bounded}
Any steady state $u \in \ell^{\infty}(\J, \R)$ of the dynamics \eqref{eq:dynamic} satisfies $u_j \in [-1,+1]$ for all $j \in \J$.
\end{lemma}
\begin{proof}
With Young's convolution inequality we get $\|a*w\|_{\infty} \leq \|a\|_1\|w\|_{\infty}$ and hence
\begin{align*}
	\|u\|_{\infty} = \|\F(u)\|_{\infty} \leq \|f(u)\|_{\infty} = f(\|u\|_{\infty}).
\end{align*}
The result follows due to the properties of $f$.
\end{proof}

\subsection{Existence and uniqueness result}
\label{subsec:Existence and uniquness result}

Let the index set be either $\Z$ or $\Z+\tfrac12$ as all results in this subsection are true in both settings, onsite and offsite.

\begin{theorem}[Existence and uniqueness]
\label{th:Uniqueness result}
For every fixed $\ka \in (0,1]$, there exists a unique solution $u \in \M \setminus\{0\}$ to the fixed point problem $u = \F(u)$.
\end{theorem}

The full result of Theorem \ref{th:Uniqueness result} does not extend to the case $\ka = 0$. In fact, for $\ka = 0$, the profile $u \in \M$ given by
\begin{align*}
	u_j := \begin{cases}
		0, \quad  &|j| \leq L, \\
		\text{sgn}(j), &|j| > L
	\end{cases}
\end{align*}
provides a solution for any $L \in \N$ showing the existence part as well as a lack of uniqueness. It follows a cascade of auxiliary results, where we suppose that $\ka \in (0,1]$ is fixed. For the sake of completeness, it should be noted that some of these results also hold for $\ka = 0$, but their proofs generally require more care.

\begin{lemma}
\label{le:invariance}
	Let $u \in \M$. Then $\F(u) \in \M$.
\end{lemma}

\begin{proof} Let $u \not \equiv 0$, otherwise the statement is trivially true. We show both $f(u) \in \M$ and $b*u \in \M$. The claimed properties for $f(u)$ follow immediately from Assumption \ref{as:function}. The convoluted $b*u$ is bounded by the normalization of $b$. The oddness and monotonicity of $b*u$ are direct consequences of the evenness and nonnegativity of $b$, respectively.
\end{proof}

\begin{lemma}
\label{le:F order}
For every $u, \tilde{u} \in \M$ we have
\begin{align*}
	u \cleq \tilde{u} \quad \Rightarrow \quad \F(u) \cleq \F(\tilde{u}).
\end{align*}
\end{lemma}

\begin{proof}
We only consider the onsite setting, offsite is analogous. It is sufficient to show
\begin{align}
\label{eq:invariance of order relation}
    \F(\tilde{u})_j \geq \F(u)_j
\end{align}
for every $j \geq 0$ since both profiles are odd due to Lemma \ref{le:invariance}. For $j \geq R$, \eqref{eq:invariance of order relation} is trivially true. Therefore,
let $0 \leq j < R$ and define $d_i :=f(\tilde{u}_i) - f(u_i)$. Then, with $d_i = -d_{-i}$, we compute
\begin{align*}
	\F(\tilde{u})_j &- \F(u)_j = \sum_{i=j-R}^{j+R} b_{i-j} d_i = \Big(\sum_{i=j-R}^{-1} b_{i-j}d_i \Big) + 0 + \Big(\sum_{i=1}^{R-j} b_{i-j} d_i \Big) + \Big(\sum_{i=R-j+1}^{j+R} b_{i-j}d_i \Big) \\
	&= \Big( \sum_{i = 1}^{R-j} (b_{i-j} - b_{-i-j}) d_i \Big) + \Big(\sum_{i=R-j+1}^{j+R} b_{i-j}d_i \Big) \geq \sum_{i=R-j+1}^{j+R} b_{i-j}d_i \geq 0
\end{align*}
where the first inequality follows by $b_{i-j} \geq b_{-i-j}$ and $d_i \geq 0$ for all $i \in \{1, ..., R-j\}$.
\end{proof}

\begin{lemma}
\label{le:M invariances}
The set $\Mu$ is invariant under $\F$ and under taking the pointwise maximum in the following sense: If $\uu^{(1)}, \uu^{(2)} \in \Mu$, then $\uu \in \Mu$ where
\begin{align}
\label{eq:max definition}
    \uu_j := \max \{\uu_j^{(1)}, \uu_j^{(2)} \}, \quad \uu_{-j} := -\uu_j, \quad j \geq 0.
\end{align}
The set $\Mo$ is invariant under $\F$ and under taking the pointwise minimum in an analogous sense as \eqref{eq:max definition}. Moreover, $\Mu$ is convex.
\end{lemma}

\begin{proof}
By Lemmas \ref{le:invariance} and \ref{le:F order}, $\F$ maps $\M$ into itself and respects the order. Therefore we readily verify the implication
\begin{align*}
	\uu \in \Mu \quad \Rightarrow \quad \uu \cleq \F(\uu) \quad \Rightarrow \quad \F(\uu) \cleq \F(\F(\uu)) \quad \Rightarrow \quad \F(\uu) \in \Mu
\end{align*}
and analogously
\begin{align*}
	\uo \in \Mo \quad \Rightarrow \quad \F(\uo) \in \Mo.
\end{align*}
Now let two subsolutions $\uu^{(1)}, \uu^{(2)} \in \Mu$ be given. Then we have
\begin{align*}
	\F(\max\{\uu^{(1)}, \uu^{(2)}\}) \cgeq \F(\uu^{(i)}) \cgeq \uu^{(i)}, \quad i \in \{1,2\},
\end{align*}
thus it follows
\begin{align*}
	\F(\max\{\uu^{(1)}, \uu^{(2)}\})  \cgeq \max\{\uu^{(1)}, \uu^{(2)}\}.
\end{align*}
The proof that $\Mo$ is invariant under $\min$ is analogous. \\
Finally, the concavity of $f$ on the positive axis implies
\begin{align*}
	f(\lambda \uu^{(1)} + (1-\lambda) \uu^{(2)} ) \cgeq \lambda f(\uu^{(1)}) + (1-\lambda)f(\uu^{(2)})
\end{align*}
for all $0 \leq \lambda \leq 1$, so the convolution with $b$ gives
\begin{align*}
	\F(\lambda \uu^{(1)} + (1-\lambda \uu^{(2)}) ) \cgeq \lambda \F(\uu^{(1)}) + (1-\lambda)\F(\uu^{(2)}) \cgeq \lambda \uu^{(1)} + (1-\lambda)\uu^{(2)},
\end{align*}
proving that $\lambda \uu^{(1)} + (1-\lambda)\uu^{(2)}$ is also a subsolution. This shows the convexity of $\Mu$.
\end{proof}

\begin{lemma}
\label{le:super positive}
Each nontrivial supersolution $\uo \in \Mo$ satisfies
\begin{align*}
    \uo_j > 0 \quad \text{and} \quad \uo_{j+R} \geq f(\uo_j)
\end{align*}
for all $j >0$ and hence $\uo_{\infty}:=\lim_{j\to\infty}\uo_j \geq 1.$ Moreover, each subsolution $\uu \in \Mu$ satisfies $\uu_{\infty}:=\lim_{j\to\infty}\uu_j \leq 1.$
\end{lemma}

\begin{proof}
\textit{\underline{About supersolutions:}} Assume we are in the onsite setting. $\uo \in \Mo$ is nontrivial, so there exists a smallest index $j_* > 0$ with $\uo_{j_*} > 0$. Suppose $j_* \geq 2$. This leads to the contradiction
\begin{align*}
	0 = \uo_{j_*-1} \geq \F(\uo)_{j_*-1} \geq b_R f(\uo_{j_*-1+R}) > 0.
\end{align*}
Hence, $\uo_1$ is positive. As $\uo$ is nondecreasing, $\uo_j$ is positive for all $j > 0$.  \\
Moreover, the monotonicity of $\uo$ implies
\begin{align*}
    \uo_{j+R} \geq (1-\ka)f(\uo_{j+R}) + \ka (a*f(\uo))_{j+R} \geq f(\uo_j)
\end{align*}
and $\uo_{\infty}\geq 1$ follows immediately. The offsite case is analogous. \\
\textit{\underline{About subsolutions:}} Assume $\uu_{\infty} > 1$, then
\begin{align*}
    c := \uu_{\infty} - f(\uu_{\infty}) > 0.
\end{align*}
For any $\epsilon > 0$ then there exists $j$ sufficiently large such that
\begin{align}
\label{eq:bound for sub 1}
    u_j - f(u_j) \geq c - \epsilon
\end{align}
and
\begin{align}
\label{eq:bound for sub 2}
    f(\uu_{j+R}) \leq f(\uu)_j + \epsilon.
\end{align}
\eqref{eq:bound for sub 1} and \eqref{eq:bound for sub 2} imply
\begin{align*}
    \F(\uu)_j \leq f(\uu_{j+R}) \leq \uu_j - c + 2\epsilon.
\end{align*}
By choosing $\epsilon$ small enough we conclude $\uu_j > \F(\uu)_j$, which is a contradiction to $\uu$ being a subsolution.
\end{proof}

\begin{corollary}
\label{col:solutions are positive}
Let $u \not \equiv 0$ be a fixed point of $u = \F(u)$ in $\M$. Then $u_j > 0$ for all $j > 0$.
\end{corollary}

\begin{proof}
Since $u$ is a supersolution, the statement follows directly by Lemma \ref{le:super positive}.
\end{proof}

\begin{lemma}
\label{le:piecewise sub}
For any given $j_*$ and $u_*$ such that $j_* > R$ and $0 < u_* < 1$ there exists a piecewise linear subsolution $\uu \in \Mu$ with $\uu_j = 0$ for $0 \leq j \leq j_*$ and $\uu_j \xrightarrow{j \to \infty} u_*$.
\end{lemma}

\begin{figure}[h]
\centering
\includegraphics[scale=0.8]{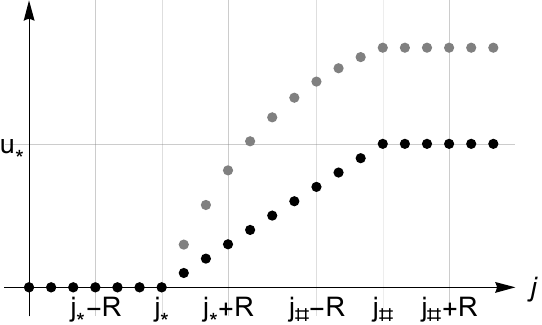}
\caption{Profiles $u$ (black) and $f(u)$ (gray) for $j \geq 0$ as used in the proof of Lemma \ref{le:piecewise sub}. Note $f(u_{j_{\#}-R})\geq u_*$.}
\label{fig:piecewise sub}
\end{figure}

\begin{proof}
For some $j_{\#} > j_*$ that we will specify later, we define a profile $u$ via
\begin{align*}
	u_j := u_* \, \max\Big\{0, \min\big\{\frac{j-j_*}{j_{\#}-j_*}, 1 \big\} \Big\}, \quad u_{-j} := -u_j \quad \forall j \geq 0.
\end{align*}
We see immediately that $u$ is odd, nondecreasing, piecewise linear and satisfies
\begin{align*}
	u_j = 0, \quad 0 \leq j \leq j_* \qquad \text{and} \qquad u_{j} \xrightarrow{j \to \infty} u_*
\end{align*}
by construction as illustrated in Figure \ref{fig:piecewise sub}.
On the one hand, for indices $0 \leq j \leq j_{\#}-R$, we observe
\begin{align}
	\label{eq:sub part 1}
	\F(u)_j &= (1-\ka)f(u_j) + \ka \sum_{i=-R}^R a_i f(u_{j+i}) \geq (1-\ka)u_j + \ka \sum_{i=-R}^R a_i u_{j+i} \nonumber \\
	&= (1-\ka)u_j + \ka \big[ a_0 u_j + \sum_{i=1}^R a_i (u_{j+i} + u_{j-i}) \big] \nonumber \\
	&\geq   (1-\ka)u_j + \ka \big[ a_0 u_j +  2 \sum_{i=1}^R a_i u_j \big] = u_j.
\end{align}
On the other hand, the assumptions on $f$ reveal that there exists some $r_* \in (0, u_*)$ with $f(r_*) = u_*$. By choosing $j_{\#}$ sufficiently large, we can guarantee $u_{j_{\#}-R} \geq r_*$. With the monotonicity of $u$ this yields
\begin{align*}
	f(u_j) \geq f(u_{j_{\#}-R}) \geq u_*  \quad \forall j > j_{\#}-R
\end{align*}
and we compute
\begin{align}
	\label{eq:sub part 2}
	\F(u)_j = (b*f(u))_j \geq u_* \geq u_j \quad \forall j > j_{\#}-R.
\end{align}
In summary, \eqref{eq:sub part 1} and \eqref{eq:sub part 2} show $\F(u) \cgeq u$, thus $u$ is indeed a subsolution.
\end{proof}

We are now able to show that profiles from $\Mo$ dominate those from $\Mu$. This not only justifies the naming \textit{supersolution} and \textit{subsolution} but also provides the core argument in both the uniqueness proof.

\begin{proposition}
\label{prop:sub smaller super}
We have $\uu \cleq \uo$ for all subsolutions $\uu \in \Mu$ and any nontrivial supersolution $\uo \in \Mo$.
\end{proposition}

\begin{figure}[h]
\centering
\includegraphics[scale=0.8]{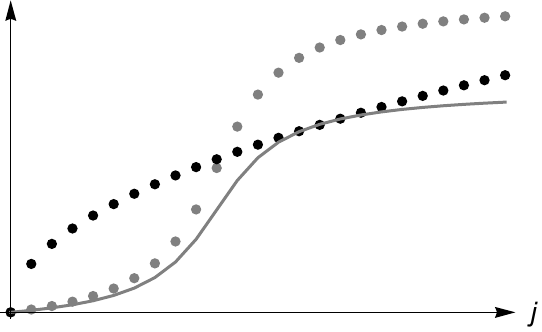}
\caption{The hypothetical situation from the proof of Proposition \ref{prop:sub smaller super}: Subsolution $\uu$ (gray), supersolution $\uo$ (black) and an interpolation of $\la \uu$ (gray line).}
\label{fig:shifted sub}
\end{figure}

\begin{proof}
Suppose $\uu \not \cleq \uo$. Then the number
\begin{align*}
	\la := \max\{\tilde{\la} \geq 0: \tilde{\la} \uu \cleq \uo\}
\end{align*}
is well-defined and satisfies
\begin{align*}
    \la \in (0,1).
\end{align*}
Here, the positivity follows from
\begin{align*}
    \la \geq \frac{\uo_1}{\max \uu}
\end{align*}
and $\uo_1 > 0$. A sketch of all profiles is given in Figure \ref{fig:shifted sub}. \\
We distinguish two cases: \\
First, let $\uo = \la \uu$ and choose some $j_* > R$. Then the strict concavity of $f$ on $[0,\infty)$ and $\la \in (0,1)$ lead to a contradiction by
\begin{align}
\label{eq:sub smaller sup contradiction 1}
	&\uo_{j_*} = \la \uu_{j_*} \leq \la \F(\uu)_{j_*} = \la (1-\ka) f(\uu_{j_*}) + \la \ka \sum_{i=-R}^R a_i f(\uu_{{j_*}-i})  \\
    &< (1-\ka) f(\la \uu_{j_*}) + \ka \sum_{i=-R}^R a_i f(\la \uu_{j_*-i}) = \F(\la \uu)_{j_*} = \F(\uo)_{j_*} \leq \uo_{j_*}.
\end{align}
Second, let $\uo \neq \la \uu$. Then there exist indices $k_*, j_* > 0$ with
\begin{align*}
	(\la \uu)_{k_*} < \uo_{k_*} \quad \text{and} \quad (\la \uu)_{j_*} = \uo_{j_*}.
\end{align*}
To verify the latter, assume
\begin{align*}
    (\la \uu)_j < \uo_j
\end{align*}
for all $j > 0$. Then, on every finite set $I = \{\alpha,..., L\} \subset \J$ with $\alpha = 1$ (onsite) resp. $\alpha = \frac12$ (offsite) the minimal distance
\begin{align*}
    d := \min\limits_{j\in I} \, ( \uo_j - \la \uu_j )
\end{align*}
is strict positive. If we define $\mu := \frac{d}{\uu_{\alpha}}$, the oddness of $\uu$ implies
\begin{align}
\label{eq:maximal la contradiction 1}
    (\la + \mu) \uu_j \leq \la \uu_j + d \leq \uo_j \quad \forall j \in I.
\end{align}
Then we have
\begin{align}
\label{eq:maximal la contradiction 2}
    \lim_{j\to\infty} \tilde{\la} \uu_j \leq \lim_{j\to\infty}  \uu_j \leq 1 \leq \lim_{j\to\infty} \uo_j
\end{align}
for any $\tilde{\la} < 1$ by Lemma \ref{le:super positive}.
In summary, \eqref{eq:maximal la contradiction 1} and \eqref{eq:maximal la contradiction 2} yield a contradiction to the maximality of $\la$. \\
Moreover, without a loss of generality, let the indices $k_*$ and $j_*$ be adjacent. We note further that $\la \uu$ is a subsolution since $\Mu$ is convex and $0 \in \Mu$. We finally obtain a contradiction by
\begin{align}
\label{eq:sub smaller sup contradiction 2}
	\uo_{j_*} = \la \uu_{j_*} \leq \F(\la \uu)_{j_*} = \sum_{i = -R}^R b_i f(\la \uu_{j_*-i}) <  \sum_{i = -R}^R b_i f(\uo_{j_*-i}) = \F(\uo)_{j_*} \leq \uo_{j_*},
\end{align}
where the strict inequality is due to the contribution coming from $k_*$.
\end{proof}

The proof of Proposition \ref{prop:sub smaller super} also reveals that we have either $\uo = \uu$ or $\uo_j > \uu_j$ for all $j > 0$ and any sub- and nontrivial supersolution $\uu$ and $\uo$. We are now able to proof the main result of this section, i.e. the existence and uniqueness of solutions of \eqref{eq:fixed point} within $\M$.

\begin{proof}[Proof of Theorem \ref{th:Uniqueness result}]
\underline{\textit{Existence:}} For any nontrivial profile $u^{(0)} \in \M$ we have
\begin{align*}
	\uu \cleq u^{(0)} \cleq \uo
\end{align*}
for a proper subsolution $\uu \in \Mu$ provided by Lemma \ref{le:piecewise sub} and the special supersolution
\begin{align*}
	\uo :=  \max \{1, \|u^{(0)}\|_{\infty} \} \text{sgn} \in \Mo.
\end{align*}
By induction we easily demonstrate that
\begin{align*}
	\uu \cleq \F(\uu) \cleq ... \cleq \F^{(n)}(\uu) \cleq u^{(n)} := \F^{(n)}(u^{(0)}) \cleq \F^{(n)}(\uo) \cleq ... \cleq \F(\uo) \cleq \uo
\end{align*}
holds for all $n \in \N$ due to Lemma \ref{le:F order} and \ref{le:M invariances}. In particular, the sequence $\big(\F^{(n)}(\uu)\big)$ is monotone increasing and bounded. Hence, the pointwise limit
\begin{align}
\label{eq:pointwise limit}
    \uu^{(n)}_j := \F^{(n)}(\uu)_j \xrightarrow{n \to \infty} \uu^{(\infty)}_j
\end{align}
exists for all $j$. With \eqref{eq:pointwise limit}, the continuity of $f$ and
\begin{align*}
    \uu_j^{(n+1)} = (1-\ka)f(\uu_j^{(n)}) + \ka \sum_{i=-R}^R a_i f(\uu_{j+i}^{(n)})
\end{align*}
follows $\uu_j^{(\infty)} = \F(\uu^{(\infty)})_j$ for all $j \in \J$. Hence, $\uu^{(\infty)} \in \M$ is a solution to the fixed point equation \eqref{eq:fixed point}. Analogously for $\uo$.

\underline{\textit{Uniqueness:}} Let $u$ and $\tilde{u}$ be two solutions in $\M$. Proposition \ref{prop:sub smaller super} implies
\begin{align*}
	\tilde{u} \cleq u, \qquad u \cleq \tilde{u}
\end{align*}
and hence $u = \tilde{u}$.
\end{proof}

The previous proof shows furthermore that all initial data in $\M$ converge for given $\ka$ to the unique solution $u^{(\infty)}$ provided by Theorem \ref{th:Uniqueness result}. The next theorem generalizes this result to an even wider class of profiles.

\begin{theorem}[Basin of attraction]
\label{th:basin of attraction}
Let $\ka \in (0,1]$ and both $j_*$ and $u_*$ be positive parameters. Then the sequence $(u^{(n)})_{n\in\N}$ from \eqref{eq:dynamic} converges to the unique steady state $u^{(\infty)}$ from Theorem \ref{th:Uniqueness result} for any  initial data $u^{(0)}$ that satisfy
\begin{align*}
    u^{(0)} \in \{u \in \ell^{\infty}(\J,\R): u \text{ is odd with } u_j \geq u_* \text{ for all } j \geq j_*\}.
\end{align*}
\end{theorem}

\begin{proof}
$u^{(0)}$ is odd and sign-consistent and the operator $\F$ and the order relation $\cleq$ work completely analogously on such profiles. The assumptions imply that there exist some nontrivial subsolution $\uu$ and supersolution $\uo$ with
\begin{align*}
    \uu \cleq u^{(0)} \cleq \uo.
\end{align*}
Hence, the sequence $(u^{(n)})_{n\in\N}$ converges to the fixed point provided by Theorem \ref{th:Uniqueness result}.
\end{proof}

What follows are some more properties of the steady states provided by Theorem \ref{th:Uniqueness result}.

\begin{lemma} Let $\ka \in (0,1]$ be fixed. The steady state $u$ from Theorem \ref{th:Uniqueness result} satisfies
\begin{align*}
	u_j \geq \frac{u_{j-1}+u_{j+1}}{2} \quad \forall \, j \geq 0
\end{align*}
and hence $u$ is convex-concave. Moreover,  $u_{\infty}:=\lim_{j\to\infty} u_j = 1.$
\end{lemma}

\begin{proof}
\textit{\underline{Convex-concave shape:}} The shifted profiles $u^{(\pm)}$ with $u_i^{(\pm)} := u_{i\pm1}$ also satisfy \eqref{eq:fixed point} and we easily check that both $\frac12 u^{(-)} + \frac12 u^{(+)}$ and $\frac12 f(u^{(-)}) + \frac12 f(u^{(+)})$ belong to $\M$. Moreover, the properties of $f$ guarantee
\begin{align*}
	f\big(\tfrac12 u_j^{(-)} + \tfrac12 u_j^{(+)}\big) \geq \tfrac12 f(u_j^{(-)}) + \tfrac12 f(u_j^{(+)}) \quad \forall j \geq 0
\end{align*}
and after convolution we obtain
\begin{align*}
	\F\big(\tfrac12 u^{(-)} + \tfrac12 u^{(+)} \big) \cgeq \tfrac12 \F( u^{(-)} )+ \tfrac12 \F ( u^{(+)} ) = \tfrac12 u^{(-)} + \tfrac12 u^{(+)}.
\end{align*}
In particular, $\frac12 u^{(-)} + \frac12 u^{(+)}$ is a subsolution, and the claim follows from Proposition \ref{prop:sub smaller super} since $u$ is a supersolution.\\
\textit{\underline{Tail behavior:}} $u_{\infty} \leq 1$ follows from Lemma \ref{le:u is bounded}, while $u_{\infty} \geq 1$ is a direct consequence of Lemma \ref{le:super positive}.
\end{proof}

Now we compare the onsite and offsite steady states.

\begin{lemma}
\label{le:comparison off and on}
    Let $(\uon_j)_{j\in\Z}$ and $(\uoff_{j+\frac12})_{j\in\Z}$ be the monotone and odd solution provided by Theorem \ref{th:Uniqueness result} in the onsite and offsite setting for some $\ka \in (0,1]$, respectively. Then we have
    \begin{align*}
        \uon_j \leq \uoff_{j+\frac12} \leq \uon_{j+1}
    \end{align*}
    for all $j \geq 0$.
\end{lemma}

\begin{figure*}[h]
\centering
\includegraphics[scale=0.8]{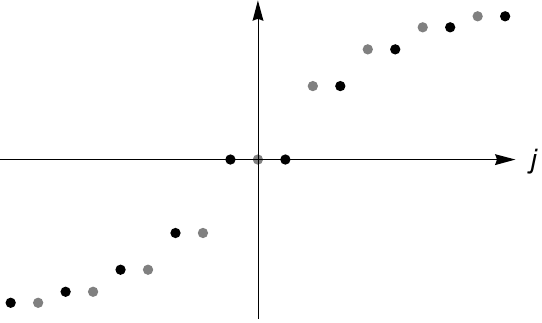}
\includegraphics[scale=0.8]{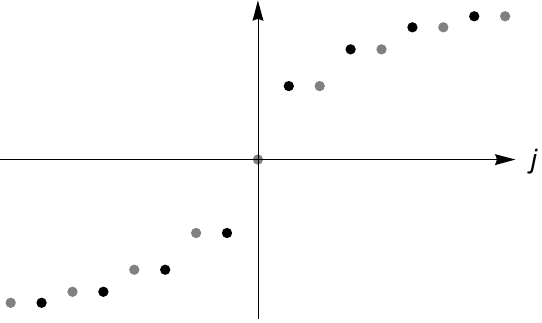}
\caption{The monotone steady state in the onsite setting (gray in both panels) can be used to construct an offsite subsolution (black in left panel) and an offsite supersolution (black in right panel), see the proof of Lemma \ref{le:comparison off and on}.}
\label{fig:onsite constructs two offsite profiles}
\end{figure*}

\begin{proof}
    Let all indices be in $\Z+\tfrac12$. The onsite solution $\uon$ can be used to define two odd and nondecreasing offsite profiles $\uu$ and $\uo$ via
    \begin{align*}
        \uu_j := \uon_{j-\frac12}, \quad \uu_{-j} := -\uon_{j-\frac12} \quad  \text{for all } j > 0
    \end{align*}
    and
    \begin{align*}
        \uo_j := \uon_{j+\frac12}, \quad \uo_{-j} := -\uon_{j+\frac12}  \quad \text{for all } j > 0.
    \end{align*}
    An illustration of these profiles is given in Figure \ref{fig:onsite constructs two offsite profiles}. Then,
    \begin{align*}
        \uon_{j-\frac12} \leq \uu_j \quad \text{and} \quad \uo_j \leq \uon_{j+\frac12} \quad \text{for all } j \in \Z+\tfrac12
    \end{align*}
   holds  by construction and we conclude
    \begin{align*}
       \F(\uon)_{j-\frac12} \leq \F(\uu)_j  \quad \text{and} \quad \F(\uo)_j \leq \F(\uon)_{j+\frac12}  \quad \text{for all } j \in \Z+\tfrac12.
    \end{align*}
    In particular, this yields
    \begin{align*}
        \uu_j = \uon_{j-\frac12} = \F(\uon)_{j-\frac12} \leq \F(\uu)_j  \quad \text{for all } j > 0
    \end{align*}
    and analogously
    \begin{align*}
        \uo_j \geq \F(\uo)_j \quad \text{for all } j > 0.
    \end{align*}
    Thus, $\uu$ and $\uo$ are sub- resp. supersolutions and with Proposition \ref{prop:sub smaller super} we infer
    \begin{align*}
        \uu_j \leq \uoff_j \leq \uo_j  \quad \text{for all } j > 0.
    \end{align*}
\end{proof}

Finally, we want to show that $u$ jumps in a certain sense at zero for sufficiently small $\ka$, in particular for $\ka$ less than
\begin{align}
\label{def:ka star}
    \ka_* := 1 - \frac{1}{f'(0)}.
\end{align}
We observe the following: For any $\ka < \ka_*$ the properties of $f$ ensure the existence of a unique zero point in $(0,1)$ of the scalar function
\begin{align}
\label{def:Phi}
    \Phi_{\ka}: \R \to \R, \quad \Phi_{\ka}(r) := r - (1-\ka)f(r).
\end{align}
We call this parameter $\nu_{\ka}$, i.e. $\nu_{\ka} \in (0,1)$ and
\begin{align}
\label{def:nu}
    \nu_{\ka} =(1-\ka)f(\nu_{\ka}).
\end{align}

\begin{figure}[h]
\centering
    \includegraphics[scale=0.8]{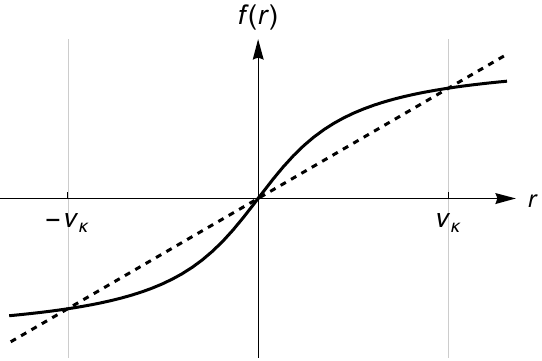}
\caption{Illustration of $\nu_{\ka}$ as the positive intersection argument of $(1-\ka)f(r)$ (solid) and $r$ (dashed) in the case $\ka < \ka_*$.}
\label{fig:f vs r}
\end{figure}

See Figure \ref{fig:f vs r} for an instance of $\nu_{\ka}$. The next lemma collects some properties of $\nu_{\ka}$.

\begin{lemma}
\label{le:properties of nu}
    Let $\ka < \ka_*$. $\nu_{\ka}$ is continuous and strict monotonically decreasing in $\ka$ with
    \begin{align*}
        \nu_{\ka} \xrightarrow{\ka \to 0} 1 \quad \text{and} \quad \nu_{\ka} \xrightarrow{\ka\to\ka_*} 0.
    \end{align*}
    Moreover,
    \begin{align}
            \label{eq:comparison of r and 1-k f}
             \begin{cases}
            r < (1-\ka) f(r), \quad & 0 < r < \nu_{\ka}, \\
            r = (1-\ka)f(r), & r = \nu_{\ka}, \\
            r > (1-\ka)f(r), & \nu_{\ka} < r < 1.
             \end{cases}
            \end{align}
\end{lemma}

\begin{proof}
    All assertions follow from the properties of $f$ and $\ka < \ka_*$.
\end{proof}

The function $\Phi_{\ka}$ and the parameters $\ka_*$ and $\nu_{\ka}$ will also play important roles in Section \ref{sec:Multi stability in various settings}.

\begin{lemma}
\label{le:jump in discrete}
    Let $\ka < \ka_*$. The steady state $u$ from Theorem \ref{th:Uniqueness result} satisfies
    \begin{align*}
        |u_j| \geq \nu_{\ka}
    \end{align*}
    for all $j$ in the offsite setting and all $j\neq0$ in the onsite setting.
\end{lemma}

\begin{proof}
    Let $j > 0$ be fixed. Then
    \begin{align*}
        u_j = \F(u)_j \geq (1-\ka)f(u_j).
    \end{align*}
    The statement follows with Corollary \ref{col:solutions are positive}, \eqref{eq:comparison of r and 1-k f} and the oddness of $u$.
\end{proof}

\subsection{Stability discussion}
\label{subsec:Stability discussion}

In this subsection, we want to discuss the stability of the unique solution provided by Theorem \ref{th:Uniqueness result}. While all results proven so far, especially the existence and uniqueness of solutions, hold in both settings, the stability highly depends on whether we use the onsite ($\J = \Z$) or offsite ($\J = \Z+\tfrac12$) setting. To distinguish the two cases more clearly, we write $\uon$ and $\uoff$ for the unique nontrivial solution in the onsite and offsite setting, respectively. We restrict our considerations naturally to allow perturbations of $\ell^{\infty}$ and start by an observation govern by the results so far.

\begin{corollary}\label{cor:oddstab}
Both $\uon$ and $\uoff$ are asymptotic stable with respect to small odd perturbations for any $\ka \in (0,1]$.
\end{corollary}

\begin{proof}
Corollary \ref{col:solutions are positive} ensures that a small odd perturbation of $\uon/\uoff$ leads to a nontrivial, sign-consistent and odd profile. Due to Theorem \ref{th:basin of attraction} and the proof of Theorem \ref{th:Uniqueness result}, this profile converges to $\uon/\uoff$ and the trajectory is bounded by some sub- and supersolution.
\end{proof}

For a further analysis, we define for a steady state $u = \F(u)$
\begin{align}
\label{eq:normdFu}
	\normdF{u} := \sup \limits_{\|w\|_{\infty} = 1} \| \partial \F(u) w \|_{\infty},
\end{align}
where $\dF{u}$ is the linearized fixed point operator with
\begin{align}
\label{eq:dFu}
	\dF{u} w = (1-\ka)f'(u)w + \ka (a * f'(u)w ).
\end{align}

\begin{lemma}
\label{le:bounds for dFu}
For any steady state $u$ (not necessarily from Theorem \ref{th:Uniqueness result}) we have
\begin{align}
\label{eq:dFu explicitely computet}
	\normdF{u} = \|(1-\ka)f'(u) + \ka (a * f'(u) )\|_{\infty}
\end{align}
and
\begin{align}
\label{eq:ineq for dFu}
    \inf\limits_{j \in \J} f'(u_j) \leq \normdF{u} \leq  \sup\limits_{j \in \J} f'(u_j).
\end{align}
\end{lemma}

\begin{proof}
    Since $f'$ and $a$ are both nonnegative, it follows that the maximizing argument $w$ in \eqref{eq:normdFu} is the constant sequence $w = (..., 1, 1, 1, ...)$ leading to \eqref{eq:dFu explicitely computet}. The two inequalities follow immediately.
\end{proof}

Using Lemma \ref{le:bounds for dFu} and the particular shape of $\uon$, $\uoff$ and $f$ we can evaluate $\normdF{\uon}$ and $\normdF{\uoff}$ as
\begin{align}
\label{eq:normdFuon}
	\normdF{\uon} &= (1-\ka) f'(0) + \ka (a * f'(\uon))_0
\end{align}
and
\begin{align}
\label{eq:normdFuoff}
	 \normdF{\uoff} &= (1-\ka) f'(\uoff_{\frac12}) + \ka (a * f'(\uoff))_{\frac12}.
\end{align}

\begin{lemma}
\label{le:uon unstable for small ka}
Let $\ka < \frac{\ka_*}{1-a_0}$ with $\ka_*$ from \eqref{def:ka star}.
Then $\uon$ is linearly unstable in $\ell^{\infty}$.
\end{lemma}

\begin{proof}
For $\ka < \frac{\ka_*}{1-a_0}$ we have
\begin{align*}
	\normdF{\uon} \geq (1-\ka)f'(0) + \ka a_0 f'(0) = f'(0) - \ka (1-a_0) f'(0) > f'(0) - \ka_* f'(0) = 1.
\end{align*}
\end{proof}

\begin{corollary}
    Let $a_0$ and $f'(0)$ be sufficiently large such that $a_0 f'(0)>1$, then $\uon$ is unstable in the sense of Lemma \ref{le:uon unstable for small ka} for all $\ka \in (0,1]$.
\end{corollary}

\begin{proof}
    The statement follows with
    \begin{align*}
        \frac{\ka_*}{1-a_0} > \frac{\ka_*}{1-\frac{1}{f'(0)}} = 1.
    \end{align*}
\end{proof}

In the offsite setting, however, a small parameter $\ka$ implies stability. But first we introduce the parameter $\ka_b$.

\begin{lemma}
\label{le:ka b}
    There exists a unique parameter $\ka_b \in (0, \ka_*)$ such that $f'(\nu_{\ka_b}) = 1$ and $f'(\nuk) < 1$ for all $0 < \ka < \ka_b$, with $\nu_{\ka}$ from \eqref{def:nu}.
\end{lemma}

\begin{proof}
    The existence and uniqueness of $\ka_b$ are granted by Lemma \ref{le:properties of nu} and the properties of $f'$.
\end{proof}

\begin{proposition}
    \label{prop:off stable}
    Let $\ka < \ka_b$ with $\ka_b$ from Lemma \ref{le:ka b}. Then $\uoff$ is asymptotic stable under any small $\ell^\infty$-perturbations.
\end{proposition}

\begin{proof}
    Since $\ka < \ka_b < \ka_*$, Lemma \ref{le:jump in discrete} implies
    \begin{align*}
        \min_j |\uoff_j| \geq \nu_{\ka}.
    \end{align*}
    Thus we have
    \begin{align*}
        \max_j f'(\uoff_j) \leq f'(\nu_{\ka}) < 1
    \end{align*}
    according to  Lemma \ref{le:ka b} and the properties of $f'$. With the upper bound in \eqref{eq:ineq for dFu} follows $\normdF{\uoff} < 1$. Hence $\F$ is a contraction near $\uoff$, which implies stability.
 \end{proof}

\section{Multi-stability in various settings}
\label{sec:Multi stability in various settings}

In the previous section, we proved that there exists exactly one nontrivial, odd and monotone solution to \eqref{eq:fixed point}. Now we want to show that there exist many stable solutions in more general settings, e.g. if $u$ is no longer odd. In particular, we  construct further solutions derived from the one found in Theorem \ref{th:Uniqueness result}. We start with the anti-continuum limit, where the parameter $\ka$ tends to zero. Afterwards, we discuss the continuous setting where we switch to $u \in \mathsf{L}^{\infty}(\R)$. That is  a preparation for what follows in the subsection about the continuum limit, where we consider a discrete $u$ again but the limit $a_0 \to 0$. Note that all following results hold in both the onsite and offsite setting; and especially in $\mathsf{L}^{\infty}$, there does not exist such a distinction.

\subsection{Anti-continuum limit}
\label{subsec:Anti-continuum limit}

Simulations of the dynamics \eqref{eq:dynamic} with arbitrary initial data quickly approach a steady state with more than one phase interface or regions of mixed-phases, see Figure \ref{fig:random data}, and there are several ways to understand this non-uniqueness analytically. In this subsection we construct a plethora of non-monotone and non-odd solutions $u(\ka)$ depending on the coupling strength $\ka$ in the \textit{anti-continuum limit} $\ka \to 0$, while the results persist for $\ka$ small enough.   \\
Let us suppose for the moment that $\ka = 0$ is a possible choice. Indeed, for $\ka = 0$, any profile $\bar{u}$ with
\begin{align}
\label{eq:u(0)}
	\bar{u}_j \in \{-1, +1\} \quad \text{for all } j
\end{align}
provides a stable steady state to \eqref{eq:dynamic}.  A solution branch $u(\ka)$ bifurcates from any of those profiles, which consists---for sufficiently small $\ka$---of stable solutions to \eqref{eq:fixed point} and admit the same number of phase transitions as $\bar{u}$. This can be proven as follows.

\begin{theorem}\label{thm:anticont}
For any given $\bar{u} \in \ell^{\infty}(\J, \R)$ as in \eqref{eq:u(0)} there exists $\hat{\ka} > 0$---which depends on $f$, $a$ and $\bar{u}$---such that for any $0 \leq \ka < \hat{\ka}$ there exists a unique $u(\ka) \in \ell^{\infty}(\J, \R)$ that
\begin{itemize}
\item[1.] is a stable steady state of the dynamics \eqref{eq:dynamic},
\item [2.] has the same number of phase changes as $\bar{u}$ since $\text{sgn} ( \bar{u}_j ) = \text{sgn} ( u(\ka)_j)$ holds for all $j$.
\end{itemize}
Moreover, $u(\cdot)$ is continuous with $u(0)=\bar{u}$.
\end{theorem}

\begin{proof}
We write the fixed point equation \eqref{eq:fixed point} as $\mathcal{G}(\ka, u) = 0$, where $\mathcal{G}: [-1,1] \times \ell^{\infty}(\J, \R) \to \ell^{\infty}(\J, \R)$ is defined by
\begin{align*}
	\mathcal{G}(\ka, u) := u - (1-\ka) f(u) - \ka a*f(u)
\end{align*}
and admits the Frechet derivative
\begin{align*}
	\partial_u \mathcal{G}(\ka, u) w = w - (1-\ka) (f'(u)w) - \ka  a* (f'(u)w) .
\end{align*}
The properties of $\bar{u}$ and $f$ imply
\begin{align*}
	0 < f'(\bar{u}_j) = f'(+1) = f'(-1) < 1 \quad \forall j.
\end{align*}
We conclude that  $\partial_u  \mathcal{G}(\ka, u)$ is continuously invertible in the point $\big(0, u(0)\big)$, where the inverse is given by the Neumann series
\begin{align*}
    \big(\partial_u  \mathcal{G}(\ka, u)\big)^{-1} = \sum_{n=0}^{\infty} \big((1-\ka) f'(u) + \ka a * f'(u)\big)^n
\end{align*}
For small $\ka$, the existence and uniqueness of $u(\ka)$ in a neighborhood of $\bar{u}$ is therefore granted by the Implicit Function Theorem.
\end{proof}

\subsection{Continuous setting}
\label{subsec:Continuous setting}

In this subsection, we 
consider $u$ and $a$ to be functions in $x \in \R$. We assume that the interactions are given by the integral operator
\begin{align}
\label{eq:cont. F}
( \F(u) )(x) := (1-\ka) f(u(x)) + \ka (a * f(u))(x)
\end{align}
with
\begin{align*}
    (a*f(u)) (x) := \int_{\R} a(x-y) f(u(y)) \dint y = \int_{\R} a(y) f(u(x-y)) \dint y .
\end{align*}
In analogy to the assumptions in the discrete setting, we suppose that the kernel $a \in \mathsf{C}^1(\R)$ is normalized, even, nonnegative, unimodal and has compact support according to
\begin{align*}
\int_{\R} a(x) \dint x = 1, \quad a(-x_1) = a(x_1) \geq a(x_2) \geq 0 \quad \text{for all} \quad 0 \leq x_1 \leq x_2
\end{align*}
and
\begin{align*}
    R := \min\{x > 0: a(x) = 0\} < \infty.
\end{align*}

That $a$ is a $\mathsf{C}^1$-function is used to show that certain steady states are differentiable, see Lemma \ref{le:continuous question} below. Next we state that there exists a steady state $u = \F(u)$ analogous to the one in Theorem \ref{th:Uniqueness result} with corresponding properties.

\begin{theorem}[Single interface steady state]
\label{th:cont. solution}
For any $0 < \ka \leq 1$ there exists an odd, nondecreasing and nontrivial solution $u \in \mathsf{L}^{\infty}(\R)$ to the fixed point equation $u = \F(u)$ with the operator $\F$ from \eqref{eq:cont. F}. This solution is convex-concave and satisfies $|u(x)| \to 1$ as $|x| \to \infty$.
\end{theorem}

\begin{figure}
    \begin{minipage}[t]{0.45\textwidth}
        \includegraphics[width=\textwidth]{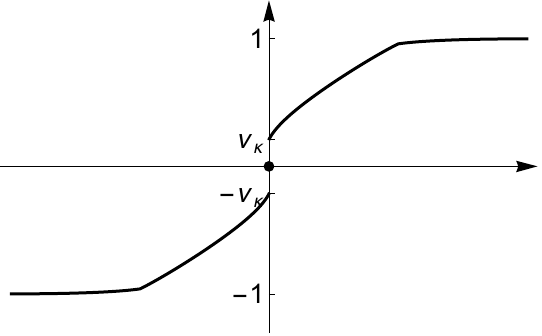}
    \end{minipage}
    \begin{minipage}[t]{0.45\textwidth}
        \includegraphics[width=\textwidth]{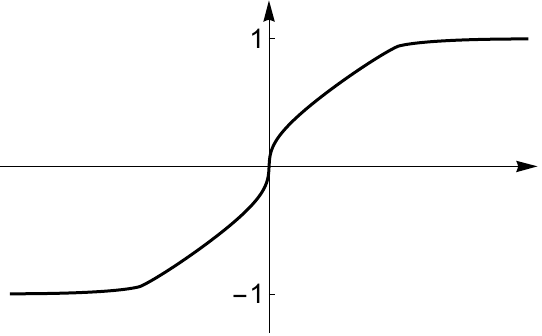}
    \end{minipage}
    \begin{minipage}[t]{0.45\textwidth}
        \includegraphics[width=\textwidth]{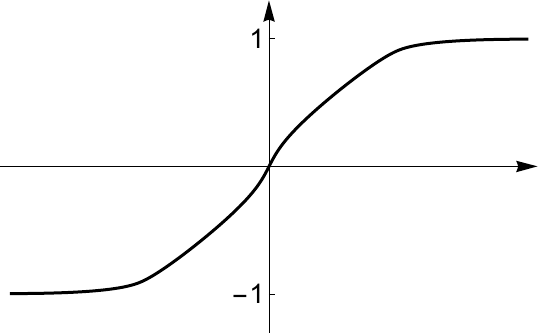}
    \end{minipage}
    \caption{Illustration of Lemma \ref{le:continuous question}: Single-interface profiles in the regimes $\ka < \ka_*$ (top left), $\ka = \ka_*$ (top right) and $\ka > \ka_*$ (bottom).}
    \label{fig:continuous question}
\end{figure}

We do not give a detailed proof of Theorem \ref{th:cont. solution} since all results from Section \ref{sec:Odd single-interface profiles} still hold in the continuous setting and can be proven completely analogously as before---with one exception: Proposition \ref{prop:sub smaller super}. There, we show
\begin{align}
\label{eq:sub smaller super point}
    \uu \cleq \uo
\end{align}
for all subsolutions $\uu$ and non-trivial supersolutions $\uo$. However, Proposition \ref{prop:sub smaller super} is only used for uniqueness and we will show an adjusted result here as well but refer to Proposition \ref{prop:cont. unique} and Corollary \ref{col:sub smaller super cont} for the details. Thereby we will use a similar but slightly different argument to the one presented in the proof of Proposition \ref{prop:sub smaller super}. Before that, we prove that \textit{any} (or foreshadowing Proposition \ref{prop:cont. unique}: \textit{the unique}) odd and monotone solution $u$ provided by Theorem \ref{th:cont. solution} is continuous if and only if $\ka$ is smaller than $\ka_*$ with
\begin{align*}
\ka_* = 1 - \frac{1}{f'(0)},
\end{align*}
first defined in \eqref{def:ka star}. For $\ka>\ka_*$, however, $u$ jumps at zero from $-\nu_{\ka}$ to $+\nu_{\ka}$ and we recall that $\nu_{\ka}$ denotes the unique positive solution of
\begin{align*}
	\nu_{\ka} = (1-\ka)f(\nu_{\ka}),
\end{align*}
see \eqref{def:nu}. See Figure \ref{fig:continuous question} for an illustration of the following result and note the similarity to Lemma \ref{le:jump in discrete}. Recall also the scalar function
\begin{align*}
    \Phi_{\ka}(r) = r - (1-\ka)f(r),
\end{align*}
which was first introduced in \eqref{def:Phi} for $\ka < \ka_*$ but which will play an important role in the further study for all $\ka \in (0,1]$.

\begin{lemma}
\label{le:continuous question}
Let $u_{\ka}$ be an (the) odd and monotone solution provided by Theorem \ref{th:cont. solution} depending on $\ka \in (0,1]$. Then, $u_{\ka}$ is $\mathsf{C}^1$ if $\ka_* < \ka \leq 1$ and $u_{\ka} - \nu_{\ka}\sgn$  is $\mathsf{C}^1$ if $0 < \ka < \ka_*$. In the critical case $\ka = \ka_*$, $u_{\ka}$ is continuous on $\R$ but only differentiable on $\R\setminus\{0\}$.
\end{lemma}

\begin{proof}
\underline{\textit{$\ka_* < \ka \leq 1:$}} $\Phi_{\ka}$ is continuous and strictly increasing due to
\begin{align*}
	\inf\limits_{r \in \R} \Phi'_{\ka}(r) = 1 - (1-\ka)f'(r) > 1 - (1-\ka_*)f'(0) = 0.
\end{align*}
This ensures that $\Phi_{\ka}$ is invertible with $\Phi^{-1}_{\ka} \in \mathsf{C}^1$ and that the fixed point equation \eqref{eq:fixed point} for $u_{\ka}$ can be expressed as
\begin{align}
\label{eq:fixed point for big kappa}
	u_{\ka} = \Phi^{-1}_{\ka}\big( \ka a*f (u_{\ka})\big).
\end{align}
\eqref{eq:fixed point for big kappa} guarantees the desired result, as $f(u_{\ka})$ is bounded by Lemma \ref{le:u is bounded} and the convolution of a $\mathsf{C}^1$-function and an $\mathsf{L}^{\infty}$-function is $\mathsf{C}^1$.
\\
\underline{\textit{$\ka = \ka_*:$}} $\Phi_{\ka}$ is still strictly increasing and continuous, but with $\Phi_{\ka}'(0)=0$, hence $\Phi_{\ka}^{-1}$ is not differentiable at zero. \\
\underline{\textit{$0 < \ka < \ka_*:$}} First, a continuous version of Lemma \ref{le:jump in discrete} implies
\begin{align}
    u_{\ka}(x) - \nu_{\ka} \geq 0 \quad \forall x\geq0.
\end{align}
Now we consider the continuous function
\begin{align*}
	\Psi_{\ka}(r) := - \Psi_{\ka}(-r) := r + \nu_{\ka} - (1-\ka) f(r + \nu_{\ka}), \quad r \geq 0.
\end{align*}
The observation
\begin{align*}
    \Psi_{\ka}(r) = \Phi_{\ka}(r+\nu_{\ka}) \quad \forall r \geq 0
\end{align*}
indicates that $\Psi_{\ka}$ is strictly increasing and $\Psi_{\ka}^{-1} \in \mathsf{C}^1$. Analogously to \eqref{eq:fixed point for big kappa}, the fixed point equation for $u_{\ka}$ can be transformed into
\begin{align*}
    u_{\ka} - \nu_{\ka}\sgn = \Psi_{\ka}^{-1} \big(\ka a*f(u_{\ka})\big).
\end{align*}
\end{proof}

Now we are finally able to show that the solution from Theorem \ref{th:cont. solution} is indeed unique for $\ka \neq \ka_*$. The case $\ka = \ka_*$ is discussed afterwards.

\begin{proposition}
\label{prop:cont. unique}
    Theorem \ref{th:cont. solution} provides a unique solution for any $\ka \in(0,1]\setminus \{\ka_* \}$.
\end{proposition}

\begin{proof}
    \underline{\textit{Part 1, Preliminaries:}}
    Suppose that $u_{\ka}$ and $v_{\ka}$ are two different nontrivial, odd and monotone steady states provided by Theorem \ref{th:cont. solution}. Without loss of generality, assume
    \begin{align}
    \label{eq: u not smaller v}
        u_{\ka} \not \preceq v_{\ka}.
    \end{align}
    \underline{\textit{Part 2, Construction of a contradiction:}} Suppose $u_{\ka} \not \preceq v_{\ka}$. We define
    \begin{align*}
        \la := \max\{\tilde{\la}\geq 0: \tilde \lambda u_{\ka} \preceq v_{\ka} \}
    \end{align*}
    and note that $\la < 1$ holds trivially. As in the proof of Proposition \ref{prop:sub smaller super}, we again consider two cases. The first case, $\la u_{\ka} = v_{\ka}$ leads to a contradiction similarly as in \eqref{eq:sub smaller sup contradiction 1}, i.e.
     \begin{align*}
        \la u_{\ka}(x_*) = \la \F(u_{\ka})(x_*) < \F(\la u_{\ka})(x_*) = \la u_{\ka}(x_*)
    \end{align*}
    for some $x_* > R$. Here we also used the positivity of $\la$ which follows directly by the observation $\la u_{\ka}(x) = v_{\ka}(x) > 0$ for all $x>0$. \\
    Second, let $\la u_{\ka} \neq v_{\ka}$. Then there exists some $x_*>0$ such that
    \begin{align*}
        \la u_{\ka} (x_*) < v_{\ka} (x_*).
    \end{align*}
    Since both $u_{\ka}$ and $v_{\ka}$ are continuous on $(0,\infty)$, see Lemma \ref{le:continuous question}, we have
    \begin{align*}
        \la u_{\ka} (\hat{x}) < v_{\ka} (\hat{x})
    \end{align*}
    for all $\hat{x}$ in a small neighborhood of $x_*$. The maximality of $\la$ ensures the existence of some $y_*>0$ with
    \begin{align}
    \label{eq:maximality implies intersection}
        \la u_{\ka} (y_*) = v_{\ka} (y_*)
    \end{align}
    and we can assume that $x_*$ and $y_*$ have at most distance $R$, such that they influence each other. To verify the existence of $y_*$ see Part 3. Finally, we obtain an analogous contradiction to \eqref{eq:sub smaller sup contradiction 2}, i.e.
    \begin{align*}
        v_{\ka}(y_*) &= \la u_{\ka}(y_*) \leq \F(\la u_{\ka})(y_*) < \F(v_{\ka})(y_*) = v_{\ka}(y_*).
    \end{align*}
    \underline{\textit{Part 3, Existence of $y_*$:}} Assume $\la u_{\ka}(x) < v_{\ka}(x)$ for all $x>0$. Analogously as in Proposition \ref{prop:sub smaller super} one can show that $\la$ is not maximal on every compact interval $[a,b]$ as well as in the asymptotic $x\to\infty$. It remains to prove that $\la$ is also not the maximal choice as $x$ approaches zero. \\
    For $\ka < \ka_*$, Lemma \ref{le:continuous question} gives
    \begin{align*}
        \lim_{x \searrow 0} \la u_{\ka}(x) = \la \nu_{\ka} < \nu_{\ka} = \lim_{x \searrow 0} v_{\ka}(x).
    \end{align*}
    For $\ka > \ka_*$, Lemma \ref{le:continuous question} ensures that the steady states $u_{\ka}$ and $v_{\ka}$ are differentiable. Thus we have
    \begin{align*}
        v_{\ka}'(0) = (1-\ka) f'(0) v_{\ka}'(0)+ \ka (a' * f(v_{\ka}))(0)
    \end{align*}
    which implies
    \begin{align*}
        v_{\ka}'(0)= c \, (a' * f(v_{\ka}))(0)
    \end{align*}
    with
    \begin{align*}
        c := \frac{\ka}{1-(1-\ka)f'(0)} > 0.
    \end{align*}
    Analogously for $u_{\ka}$. We then compute
    \begin{align*}
        &(\la u_{\ka}')(0) = c \, \la (a' * f(u_{\ka}) ) (0) = 2 c \la \int_{0}^{\infty} a'(-y) f(u_{\ka}(y)) \dint y \\
        &< 2 c \int_{0}^{\infty} a'(-y) f(\la u_{\ka}(y)) \dint y = c \, (a' * f(\la u_{\ka}) )(0) < c \, (a' * f(v_{\ka}) )(0) = v_{\ka}'(0),
    \end{align*}
    where we used that $a'$ is even with $a'(-x) = -a'(x) > 0$ for all $x>0$.
\end{proof}

\begin{remark}
    Under suitable extra assumptions on $f$, e.g. $f\in \mathsf{C}^3$ with $f'''(0) \neq 0$, it is possible to expand solutions $v_\ka$ and $u_\ka$ near $0$ with leading terms proportional to $x^{1/3}$ and obtain a contradiction similar to the case $\ka>\ka_*$, such that uniqueness still holds.
\end{remark}

Proposition \ref{prop:cont. unique} also implies that a continuous version of Proposition \ref{prop:sub smaller super} is true. This can be proven as follows.

\begin{corollary}
\label{col:sub smaller super cont}
   For $\ka \in (0,1] \setminus \{ \ka_* \}$ We have $\uu \cleq \uo$ for every subsolution $\uu$ and all supersolutions $\uo \not \equiv 0$.
\end{corollary}

\begin{proof}
    Suppose $\uu \not \preceq \uo$. Then there exists some $\xi > 0$ with
    \begin{align*}
        \uo(\xi) < \uu(\xi).
    \end{align*}
    Analogously to the existence proof in Theorem \ref{th:Uniqueness result}, there exists a solution $u_{\ka}$ with
    \begin{align*}
        \uu \preceq u_{\ka} \preceq \sgn
    \end{align*}
    and a solution $v_{\ka}$ with
    \begin{align}
    \label{eq:estimates for v}
        0 \prec p \preceq v_{\ka} \preceq \uo
    \end{align}
    to the fixed point equation \eqref{eq:fixed point}, where $p$ denotes an appropriate piecewise linear profile provided by a continuous version of Lemma \ref{le:piecewise sub}. Therefore, we have $v_{\ka}(\xi) < u_{\ka}(\xi)$ which is a contradiction to the uniqueness of the steady state.
\end{proof}

\begin{figure*}[h]
\centering
\includegraphics[scale=0.8]{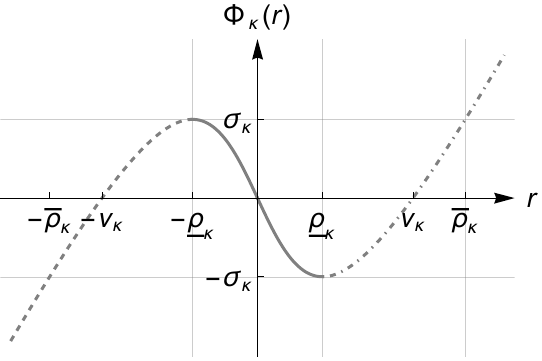}
\caption{$\Phi_{\ka}$ for $\ka < \ka_*$ with the parameters from Lemma \ref{le:aux parameters}. The dashed, solid and dot-dashed lines represent the inverse functions of $\varphi^{(-)}, \varphi^{(0)}$ and $\varphi^{(+)}$, respectively.}
\label{fig:Phi small kappa}
\end{figure*}

For a further analysis we introduce---depending on a given steady state $u$ (not necessarily in $\M$)---the \textit{extended graph}
\begin{align*}
	U := \{ (x,r) : r = (1-\ka) f(r) + v(x), x \in \R\}, \qquad v := \ka a*f (u).
\end{align*}
We note that
\begin{align*}
	\text{graph } u = \{ (x,u(x)) : x \in \R \} \subseteq U
\end{align*}
holds for every steady state $u$ and its corresponding extended graph $U$. From a heuristic point of view, the extended graph is related to \textit{particle switches}. In fact, if we change $u$ in a finite number of points the function or \textit{background field} $v$ does not alter due to the convolution with $a$. The extended graph $U$ then explains which particles are allowed to switch to which positions. We only consider the case of finitely many switching particles but all results hold analogously when the set of all these particles is of measure zero. \\
The following lemma introduces some new parameters corresponding to the previously defined function
\begin{align*}
	\Phi_{\ka}(r) = r - (1-\ka)f(r)
\end{align*}
in the case of $\ka < \ka_*$. These parameters are illustrated in Figure \ref{fig:Phi small kappa}. Theorem \ref{th:extended graph} then characterizes depending on $\ka$ the extended graph corresponding to the single-interface steady states provided by Theorem \ref{th:cont. solution}.

\begin{lemma}
\label{le:aux parameters}
Let $0 < \ka < \ka_*$. Then there exist unique positive numbers $\rhou,\rhoo$ and $\sigma_{\ka}$ such that
\begin{align*}
	f'(\rhou) = \frac{1}{1-\ka}, \qquad \sigma_{\ka} = -\Phi_{\ka}(\rhou) = \Phi_{\ka}(\rhoo).
\end{align*}
There exist two strictly increasing and bijective functions
\begin{align*}
	\varphi_{\ka}^{(-)}: (-\infty, + \sigma_{\ka} ] \to (-\infty, - \rhou], \qquad \varphi_{\ka}^{(+)}: [- \sigma_{\ka}, +\infty) \to [+\rhou, +\infty)
\end{align*}
along with a strictly decreasing and bijective function
\begin{align*}
	\varphi_{\ka}^{(0)} :  [- \sigma_{\ka}, + \sigma_{\ka}] \to [-\rhou, +\rhou]
\end{align*}
such that
\begin{align*}
	\Phi_{\ka}\big(\varphi^{(i)}(s)\big) = s
\end{align*}
is satisfied for any $i \in \{-, 0, +\}$ and all $s$ in the corresponding domain. Moreover, there exists a unique solution $\ka_{\#} \in (0, \ka_*)$ to the equation
\begin{align*}
	\sigma_{\ka_{\#}} = \ka_{\#}
\end{align*}
with $\sigma_{\ka} > \ka$ and $\sigma_{\ka} < \ka$ for $0<\ka<\ka_{\#}$ and $\ka_{\#} < \ka < \ka_*$, respectively.
\end{lemma}

\begin{proof}
First we observe
\begin{align}
\label{eq:critical points of Phi}
	\Phi_{\ka}'(r) = 0 \quad \Leftrightarrow \quad f'(r) = \frac{1}{1-\ka}.
\end{align}
Given $0 < \ka < \ka_*$, it follows
\begin{align*}
	f'(1) < 1 \leq \frac{1}{1-\ka} < \frac{1}{1-\ka_*} = f'(0),
\end{align*}
what ensures together with the strict concavity on $[0,1]$ the existence and uniqueness of $\rhou \in (0,1) $ as claimed above. Define $\sigma_{\ka} := -\Phi_{\ka}(\rhou)$. With
\begin{align*}
	\Phi''_{\ka}(\rhou) = -(1-\ka)f''(\rhou) > 0
\end{align*}
follows that $\Phi_{\ka}$ has a local minimum at $(\rhou, -\sigma_{\ka})$. Due to symmetry reasons $\Phi_{\ka}$  has a local maximum at $(-\rhou, \sigma_{\ka})$ and we note that these two are the only local extrema. This implies that $\Phi_{\ka}$ is strictly increasing on $I^{(-)} := (-\infty, -\rhou]$ and $I^{(+)} := [+\rhou, +\infty)$ with
\begin{align*}
	\Phi_{\ka}(I^{(-)}) = (-\infty, +\sigma_{\ka}] \quad \text{and} \quad \Phi_{\ka}(I^{(+)}) = [-\sigma_{\ka}, +\infty),
\end{align*}
while it is strictly decreasing on $I^{(0)} := [-\rhou, +\rhou]$ with
\begin{align*}
	\Phi_{\ka}(I^{(0)}) = [-\sigma_{\ka}, +\sigma_{\ka}].
\end{align*}
Hence, the three functions $\varphi_{\ka}^{(-)}, \varphi_{\ka}^{(0)}$ and $\varphi_{\ka}^{(+)}$ exist as inverses of the three restrictions of $\Phi_{\ka}$ from above. The existence of $\rhoo$ can be proven analogously. The existence and uniqueness of $\ka_{\#}$ also follow by the properties of $\Phi_{\ka}$, e.g. we obtain
\begin{align*}
    \sigma_{\ka} \xrightarrow{\ka \to 0} 1 \quad \text{and} \quad  \sigma_{\ka} \xrightarrow{\ka \to \ka_*} 0.
\end{align*}
\end{proof}

\begin{theorem}[Extended graph for odd and monotone steady states]
\label{th:extended graph}
Let $u_{\ka}$ be the fixed point from Theorem \ref{th:cont. solution} and $U_{\ka}$ its corresponding extended graph. Then: \\
For $\ka_* \leq \ka \leq 1$, particle switches are not feasibly since we have
\begin{align*}
    U_{\ka} = \text{graph}\,u_{\ka}.
\end{align*}
For $\ka_{\#} \leq \ka < \ka_*$, only certain finitely many particles can switch since 
\begin{align*}
    U_{\ka} = &\big\{ \big(x, \varphi_{\ka}^{(-)}(v(x)) \big) : x \leq \xi_{\ka} \big\} \\
    &\cup \big\{ \big(x,\varphi_{\ka}^{(0)}(v(x)) \big) : |x| \leq \xi_{\ka} \big\} \cup \big\{ \big(x,\varphi_{\ka}^{(+)}(v(x)) \big) : x \geq -\xi_{\ka} \big\}
\end{align*}
with
\begin{align*}
    \xi_{\ka} := \max \{ x \geq 0 : u_{\ka}(x) = \rhoo \} \in (0,\infty).
\end{align*}
For $0 < \ka < \ka_{\#}$, any finite set of particles is allowed to switch. In particular, we have
\begin{align*}
	U_{\ka} = \bigcup_{i \in \{\ell,m,r\} } \{\varphi_{\ka}^{(i)} \big( v_{\ka}(x) \big) : x \in \R \}.
\end{align*}
\end{theorem}

\begin{proof}
We use the auxiliary results from Lemma \ref{le:aux parameters}.
The goal is to find all solutions $r$ of
\begin{align}
\label{eq:equation of U}
    \Phi_{\ka}(r) =  v(x),
\end{align}
for any fixed $x$ where $v = \ka a * f(u_{\ka})$ is fixed. \\
\underline{$\ka_* \leq \ka \leq 1$:} $\Phi_{\ka}$ is invertible and it follows that
\begin{align*}
    r = \Phi_{\ka}^{-1}( v(x) )
\end{align*}
is a solution of \eqref{eq:equation of U}. The claim follows since $(x, u_{\ka}(x))$ is a solution. \\
\underline{$0 < \ka < \ka_{\#}$:} We have
\begin{align*}
    v(x) = \ka a * f(u) (x) \in [-\ka, \ka].
\end{align*}
For $\ka < \ka_{\#}$ we have $\sigma_{\ka} > \ka$ and thus
\begin{align*}
    |v(x)| \leq \sigma_{\ka} \quad \forall \, x \in \R.
\end{align*}
Hence, $v(x)$ is in the domain of $\varphi^{(-)}, \varphi^{(0)}$ and $\varphi^{(+)}$, see also Figure \ref{fig:Phi small kappa}. Thus,
\begin{align*}
    r = \varphi^{(i)}(v(x)), \quad i \in \{(-), (0), (+) \}
\end{align*}
are three solutions to \eqref{eq:equation of U} for every given $x\in\R$. \\
\underline{$\ka_{\#} \leq \ka < \ka_*$:} Here, $\ka > \sigma_{\ka}$. Therefore any $x > \xi_{\ka}$ satisfies $v(x) > \sigma_{\ka}$ and vice versa. Hence,
\begin{align*}
    r = \varphi^{(+)}(v(x))
\end{align*}
is the only solution to \eqref{eq:equation of U}. The case $v(x) < -\sigma_{\ka}$ is analogous.
\end{proof}

Notice that the two bifurcation parameters $\ka_*$ and $\ka_{\#}$ are independent of the kernel $a$. The position $\xi_{\ka}$, however, depends on both $f$ and $a$. We  emphasize that Lemma \ref{le:aux parameters} implies that the bifurcation at $\ka_{\#}$ is in the following sense universal.

\begin{remark}
    Let $0 < \ka < \ka_{\#}$ and $u$ be any (not necessarily $u \in \M$) steady state of the dynamics \eqref{eq:dynamic} with $\F$ from \eqref{eq:cont. F}. Then the corresponding extended graph $U$ consists of three smooth and disjoint graphs.
\end{remark}

\subsection{Continuum limit}
\label{subsec:Continuum limit}

In this section we return to the discrete setting with $u \in \ell^{\infty}(\J, \R)$ and \
\begin{align*}
    \F(u)_j = (1-\ka)f(u_j) + \ka (a*f(u))_j, \quad (a*f(u))_j = \sum_{i = -R}^R a_i f(u_{j-i}).
\end{align*}
We aim to use our new understanding of the continuum setting. Therefore, we focus on the \textit{continuum limit}, so we assume the kernel $a$ satisfies
\begin{align*}
    a_0 =: \epsilon > 0
\end{align*}
for $\epsilon$ sufficiently small. Therefore, $R \geq c \epsilon^{-1}$. The extended graph $U$ corresponding to a steady state $u$ here is
\begin{align*}
    U := \{ (j,r) : r = (1-\ka)f(r) + v_j, j \in \J \}, \quad v:= \ka a * f(u).
\end{align*}

The goal is again to understand when and when not particle switches are allowed. An important distinction to the continuous setting is the fact that even a single particle switch influences the background field. Therefore, the extended graph does not describe all possible switches like before. The parameters $\nu_{\ka}, \rhou, \rhoo$ and $\sigma_{\ka}$ from the previous section remain the same.

\begin{lemma}
    Let $u$ be a steady state and $U$ its corresponding extended graph. Then
    \begin{align*}
        \text{graph} \, u := \{ (j, u_j) : j \in \J \} \subseteq U,
    \end{align*}
    where equality holds when $\ka \geq \ka_*$. Furthermore, for all $0 < \ka < \ka_*$,  \\
    1. $U$ is given by
    \begin{align*}
        U = \big\{ \big(j, \varphi_{\ka}^{(-)}(v_j) \big) : j \in J_1\big\} \cup \big\{ \big(j,\varphi_{\ka}^{(0)}(v_j \big) : j \in J_2 \big\} \cup \big\{ \big(j,\varphi_{\ka}^{(+)}(v_j) \big) : j \in J_3 \big\}
    \end{align*}
    \phantom{1. }for some index sets $J_1, J_2, J_3 \subseteq \J$. \\
    2. If $u_j < -\rhou$ resp. $u_j > \rhou$,
    \begin{align}
    \label{eq:two possible positions of uj}
        u_j =  \varphi_{\ka}^{(-)}(v_j) \quad \text{resp.} \quad u_j = \varphi_{\ka}^{(+)}(v_j).
    \end{align}
\end{lemma}

\begin{proof}
    All statements follow immediately from the observation that the properties of $\Phik$ does not depend on whether we are in a continuous or discrete setting.
\end{proof}

A key ingredient to our analysis is the norm
\begin{align*}
	\normdF{u} := \sup \limits_{\|w\|_{\infty} = 1} \| \partial \F(u) w \|_{\infty} = \|(1-\ka) f'(u) + \ka (a * f'(u)) \|_{\infty}
\end{align*}
that was introduced in \eqref{eq:normdFu}. We first collect some auxiliary results before we formulate the main result in Theorem \ref{th:non-uniqueness} respective Proposition \ref{prop:non-uniqueness single interface}.

\begin{lemma}
\label{le:stable solutions are not on zero branch}
    Let $0 < \ka < \ka_*$. Then every stable steady state $u \in \ell^{\infty}(\J, \R)$ with $\normdF{u} \leq 1$ satisfies
    \begin{align*}
        \inf\limits_{j \in \J} |u_j| \geq \rhou + c\ka\epsilon
    \end{align*}
    for some positive constant $c$ depending on $f$.
\end{lemma}

\begin{proof}
    Let $m \in \J$ be arbitrarily fixed and $\delta_m$ the discrete Dirac located in $j = m$. Using the nonnegativity of $f'$ and $a$ we compute
    \begin{align*}
        1 \geq \normdF{u} \geq \| \dF{u} d_m \|_{\infty} = (\dF{u}d_m)_m = (1-\ka+\ka\epsilon)f'(u_m).
    \end{align*}
    This implies
    \begin{align*}
        f'(|u_m|) = f'(u_m) \leq \frac{1}{1-\ka+\ka \epsilon} < \frac{1}{1-\ka} = f'(\rhou).
    \end{align*}
   Therefore, $|u_m| > \rhou$ and it follows that
   \begin{align}
   \label{eq:estimate for f'(um)}
       f'(|u_m|) \leq f'(\rhou) - \frac{1}{1-\ka} + \frac{1}{1-\ka+\ka \epsilon} \leq f'(\rhou) - \ka \epsilon.
   \end{align}
   The claim then follows by inserting
   \begin{align*}
       f'(|u_m|) = f'(\rhou) + (|u_m| - \rhou) f''(\theta)
   \end{align*}
   into \eqref{eq:estimate for f'(um)} and with $f''(\theta) < 0$ for some $\theta\in(\rhou, |u_m|)$.
\end{proof}

\begin{lemma}
\label{le:norm estimate for similar profiles}
    Let $m\in\J$ and $u, \breve{u} \in \ell^{\infty}(\J, \R)$ such that $u_j = \breve{u}_j$ for all $j \neq m$. Then we have
    \begin{align*}
        \normdF{\breve{u}} \leq \normdF{u} + (1-\ka + \ka \epsilon) \big(f'(\breve{u}_m) - f'(u_m) \big)_+.
    \end{align*}
    Here, $(\cdot)_+$ denotes the positive part $(\cdot)_+ := \max\{0, \cdot\}.$
\end{lemma}

\begin{proof}
In case of $f'(\breve{u}_m) \leq f'(u_m)$ we have $f'(\breve{u}) \leq f'(u)$ and $a*f'(\breve{u}) \leq a*f'(u)$ pointwise. Hence, $\normdF{\breve{u}}\leq \normdF{u}$ holds. Otherwise, with $d_m$ as before and $\|a*d_m\|_{\infty} = \epsilon$, we compute
\begin{align*}
    &\normdF{\breve{u}} = \| (1-\ka)f'(\breve{u}) + \ka a * ( f'(\breve{u})) \|_{\infty} \\
    &=  \| (1-\ka) (f'(u) + [f'(\breve{u})-f'(u)]d_m ) + \ka a * ( f'(u) + [f'(\breve{u})-f'(u)]d_m ) \|_{\infty} \\
    &\leq \normdF{u} + (1-\ka) \| [f'(\breve{u})-f'(u)]d_m \|_{\infty} + \ka \|a * ( [f'(\breve{u})-f'(u)]d_m )\|_{\infty} \\
    &\leq \normdF{u} + (1-\ka)(f'(\breve{u}_m)-f'(u_m)) + \ka (f'(\breve{u}_m)-f'(u_m)) \|a*d_m\|_{\infty} \\
    &= \normdF{u} + (1-\ka + \ka \epsilon)(f'(\breve{u}_m)-f'(u_m)).
\end{align*}

\end{proof}

\begin{lemma}
\label{le:aux parameters discrete}
    For any $0 < \ka < \ka_*$ and all $\delta > 0$ there exist positive constants $\muu, \muo$ and $\etakadel$ such that
    \begin{itemize}
        \item[1.] $\nuk \in [\muu, \muo] \subset [\rhou, \rhoo]$, \smallskip
        \item[2.] $\Phik(\muu) = -\etakadel$ and $\Phik(\muo) = +\etakadel$, \smallskip
        \item[3.] $|f'(\varphi_{\ka}^{(+)}(s)) - f'(\varphi_{\ka}^{(-)}(s))| \leq \delta$ for all $s \in [-\etakadel, +\etakadel]$.
    \end{itemize}
\end{lemma}

\begin{proof}
    See Figure \ref{fig:Phi small kappa}, especially for the first two claims. $\Phi_{\ka}(\pm\nu_{\ka}) = 0$ implies $\varphi_{\ka}^{(\pm)}(0) = \pm \nuk$, thus
    \begin{align*}
        |f'(\varphi_{\ka}^{(+)}(0)) - f'(\varphi_{\ka}^{(-)}(0))| = 0.
    \end{align*}
    The continuity of $f' \circ \varphi_{\ka}^{(\pm)}$ guarantees that we can choose $\muu$ and $\muo$ so close to $\nuk$ such that $\etakadel$ is sufficiently small and
    \begin{align*}
        |f'(\varphi_{\ka}^{(+)}(s)) - f'(\varphi_{\ka}^{(-)}(s))| \leq \delta
    \end{align*}
    holds for all $s \in [-\etakadel, +\etakadel]$.
\end{proof}

\begin{lemma}
\label{le:d_ka}
    For $0 < \ka < \ka_*$, let
    \begin{align*}
        d_{\ka} := \inf\limits_{|s| \leq \sigma_{\ka}} \big(\varphi_{\ka}^{(+)}(s) - \varphi_{\ka}^{(-)}(s)\big).
    \end{align*}
    Then, the infimum is attained at $\pm\sigma_{\ka}$ and $d_{\ka} = \rhoo + \rhou > 0$.
\end{lemma}

\begin{proof}
    We have
     \begin{align*}
        \varphi_{\ka}^{(+)}(-\sigma_{\ka}) - \varphi_{\ka}^{(-)}(-\sigma_{\ka}) =  \varphi_{\ka}^{(+)}(\sigma_{\ka}) - \varphi_{\ka}^{(-)}(\sigma_{\ka}) = \rhoo + \rhou > 0.
    \end{align*}
   $\Phi_{\ka}$ is concave on $(-\infty, 0]$ and convex on $[0, +\infty)$. So $\varphi_{\ka}^{(-)}$ is convex while $\varphi_{\ka}^{(+)}$ is concave. Hence, for any $0 < \la < 1$ and $s :=  (1-\la)(-\sigma_{\ka}) + \la \sigma_{\ka} \in (-\sigma_{\ka}, +\sigma_{\ka})$, the inequalities
   \begin{align*}
        &\varphi_{\ka}^{(+)}(s) \geq (1-\la) \varphi_{\ka}^{(+)}(-\sigma_{\ka}) + \la \varphi_{\ka}^{(+)}(\sigma_{\ka}), \\
        &\varphi_{\ka}^{(-)}(s) \leq (1-\la) \varphi_{\ka}^{(-)}(-\sigma_{\ka}) + \la \varphi_{\ka}^{(-)}(\sigma_{\ka})
    \end{align*}
   hold. The claim follows immediately.
\end{proof}

We are now able to formulate the main result on admissible phase switches. For that, recall the \textit{background field} $v$ with
\begin{align*}
    v_j = \ka (a * f(u) )_j
\end{align*}
and all parameters associated to the function $\Phi_{\ka}$.

\begin{theorem}
\label{th:non-uniqueness}
    There exist constants $C_1, C_2 > 0$, that depend only on $f$, such that 
    for all $0 < \ka < \ka_*$, $0 < \delta < 1$, all  $\epsilon < C_1 \ka \delta^2$ and every steady state $u$ with
    \begin{itemize}
        \item[1.] $\normdF{u} < 1 - \delta$, \quad (asymptotic stability) \smallskip
        \item[2.] $\min\limits_{j\in\J} |v_j| \leq \etakadel$ \quad \,\,\,\,\,\,\,(non-degenerate extended graph)
    \end{itemize}
   there  exist alternative steady states $\ut$ that
    \begin{itemize}
        \item[1.] are related to phase switches, \smallskip
        \item[2.] have almost the same background field, i.e. $\|\vt-v\|_{\infty} \leq C_2 \ka \sqrt{\epsilon}$, \smallskip
        \item[3.] are far away from $u$ in the sense of $\|\ut - u\|_{\infty} \geq d_{\ka} - \sqrt{\ka \epsilon}$,\smallskip
        \item[4.] are asymptotic stable with $\normdF{\ut} < 1$,
    \end{itemize}
    where $d_{\ka}$ from Lemma \ref{le:d_ka} does not depend on $a$.
\end{theorem}

\begin{proof}
    \underline{Candidate for alternative solution:} We choose $m \in \J$ such that $|v_m| \leq \etakadel$. The stability of $u$, Lemma \ref{le:stable solutions are not on zero branch} and \eqref{eq:two possible positions of uj} imply
    \begin{align*}
        u_m =  \varphi_{\ka}^{(-)}(v_m) \qquad \text{or} \qquad u_m =  \varphi_{\ka}^{(+)}(v_m).
    \end{align*}
    Then we define $\breve{u} \in \ell^{\infty}(\J, \R)$ by
    \begin{align*}
        \breve{u}_j = u_j \quad \forall\,j\neq m \qquad \text{and} \qquad \breve{u}_m = \varphi_{\ka}^{(-)}(v_m) \quad \text{or} \quad \breve{u}_m = \varphi_{\ka}^{(+)}(v_m)
    \end{align*}
    such that $\breve{u}_m \neq u_m$. This implies
    \begin{align}
    \label{eq:norm breve u}
        \breve{u} = (1-\ka) f( \breve{u}) + \ka a * f(u), \qquad \normdF{\breve{u}} < 1 - (1-\epsilon)\ka\delta < 1,
    \end{align}
    where the latter follows from Lemma \ref{le:norm estimate for similar profiles} and Lemma \ref{le:aux parameters discrete} along with $\normdF{u} < 1 - \delta$. Our strategy is to construct an alternative solution $\ut = \breve{u} + w$, i.e. $\ut = \F(\ut)$, by showing the existence of a small corrector $w$ satisfying
    \begin{align}
    \label{eq:eq for w}
        w = \dF{\breve{u}}w + \Vcal + \Scal(w), \qquad \Scal(w) := (1-\ka)\Rcal(w) + \ka a * \Rcal(w),
    \end{align}
    where
    \begin{align*}
        \Vcal := \breve{v} - v = \ka a * ( f(\breve{u}) - f(u) ) \quad \text{and} \quad \Rcal(w) := f(\breve{u}+ w) - f(\breve{u}) - f'(\breve{u})w
    \end{align*}
    denote the mean field corrector and the nonlinear remainder terms, respectively. \\
    \underline{A priori estimates:} We first combine the Young estimate $\|a*\cdot\|_{\infty} \leq \|a\|_{\infty} \|\cdot\|_1 = \epsilon \|\cdot\|_1$ with the properties of $f$ to obtain
    \begin{align}
    \label{eq:estimate for V}
        \|\Vcal\|_{\infty} \leq  \ka \epsilon| f(\breve{u}_m) - f(u_m)| = c_1 \ka \epsilon
    \end{align}
    for some $c_1 > 0$ which  only depends on $f$. Using Young's convolution inequality in the form $\|a * \cdot \|_{\infty} \leq \|a\|_1 \|\cdot\|_{\infty} = \|\cdot\|_{\infty}$, we  estimate
    \begin{align}
    \label{eq:estimate for Sw}
        \|\Scal(w)\|_{\infty} \leq \|\Rcal(w)\|_{\infty} \leq c_2 \|w\|_{\infty}^2,
    \end{align}
    where $c_2$ also depends only on $f$. Finally we analogously get
    \begin{align}
    \label{eq:estimate for Sw-Swt}
        \|\Scal(w) - \Scal(\wt) \|_{\infty} \leq \|\Rcal(w) - \Rcal(\wt) \|_{\infty} = \|c_3 ( w^2 - \wt^2 )\|_{\infty}  \leq c_3 ( \|w\|_{\infty} + \|\wt\|_{\infty}) \|w - \wt\|_{\infty}.
    \end{align}
    \underline{Fixed point argument:} By \eqref{eq:norm breve u}, the operator $\text{id} - \dF{\breve{u}}: \ell^{\infty}(\J, \R) \to \ell^{\infty}(\J, \R)$ is continuously invertible, where the inverse is given by the Neumann series $\sum_{n = 0}^{\infty} \dF{\breve{u}}^n$ and satisfies
    \begin{align*}
        \| (\text{id}- \dF{\breve{u}})^{-1}\| \leq \sum_{n=0}^{\infty} ( 1 - (1-\epsilon)\ka \delta )^n = \frac{1}{(1-\epsilon)\ka\delta}.
    \end{align*}
    Then $w$ as in  \eqref{eq:eq for w} can  be written as
    \begin{align*}
        w = \Gcal(w) := (\text{id}- \dF{\breve{u}})^{-1} ( \Vcal + \Scal(w) ).
    \end{align*}
    With \eqref{eq:estimate for V} and \eqref{eq:estimate for Sw} we verify the implication
    \begin{align*}
        \|w\|_{\infty} \leq \sqrt{\ka \epsilon} \quad \Rightarrow \quad \|\Gcal(w) \|_{\infty} \leq (c_1 + c_2) \frac{\epsilon}{(1-\epsilon)\delta}.
    \end{align*}
    With \eqref{eq:estimate for Sw-Swt} and the linearity of $(\text{id}-\dF{\breve{u}})^{-1}$ we observe
    \begin{align*}
        \|w\|_{\infty}, \|\wt\|_{\infty} \leq \sqrt{\ka \epsilon} \quad \Rightarrow \quad \|\Gcal(w) - \Gcal(\wt) \|_{\infty}  \leq 2c_3 \frac{\sqrt{\ka \epsilon}}{\ka(1-\epsilon)\delta}(\|w\|_{\infty}-\|\wt\|_{\infty}).
    \end{align*}
    By choosing $C_1 > 0$ sufficiently small we can ensure
    \begin{align*}
        \frac{\sqrt{C_1}}{1-C_1\ka_*} \leq \min\Big\{\frac{1}{c_1 + c_2},\frac{1}{2c_3} \Big\}.
    \end{align*}
   Hence, every sufficiently small $C_1 > 0$ with $\epsilon < C_1 \ka \delta^2$ yields the implication
     \begin{align*}
        \epsilon < C_1 \ka \delta^2 \quad \Rightarrow \quad \frac{\sqrt{\ka \epsilon}}{\ka(1-\epsilon)\delta} < \frac{\sqrt{C_1}}{1-C_1 \ka \delta^2} < \frac{\sqrt{C_1}}{1-C_1\ka_*} \leq \min\Big\{\frac{1}{c_1 + c_2},\frac{1}{2c_3} \Big\}.
    \end{align*}
    We therefore conclude that $\Gcal$ is a contradiction on the $\ell^{\infty}$-ball with radius $\sqrt{\ka\epsilon}$ provided that $\epsilon$ does not exceed the given bound. The existence of $w$ with $\|w\|_{\infty} \leq \sqrt{\ka\epsilon}$ is therefore granted by Banach's fixed-point theorem. Hence, $\ut$ exists and satisfies
    \begin{align*}
        \|u - \ut\|_{\infty} \geq \|u-\breve{u}\|_{\infty} - \|w\|_{\infty} \geq d_k - \sqrt{\ka\epsilon}
    \end{align*}
    by Lemma \ref{le:d_ka}. Using Young's Inequality and a Taylor expansion of $f$ around $\breve{u}$ we have
    \begin{align}
    \label{eq:estimate for vt - vbreve}
        \|\vt-\breve{v}\|_{\infty} \leq  \ka \|f(\breve{u}+w)-f(\breve{u}) \|_{\infty} \leq c_4 \ka^{\frac32} \sqrt{ \epsilon},
    \end{align}
    where the constant $c_4$ is completely determined by $f$. Finally, \eqref{eq:estimate for vt - vbreve} implies
    \begin{align*}
        \|v-\vt\|_{\infty} \leq c_4 \ka^{\frac32} \sqrt{\epsilon} + c_1 \ka \epsilon \leq C_2 \ka \sqrt{ \epsilon}
    \end{align*}
    for some constant $C_2$, which, just like $C_1$, depend only on the nonlinearity $f$.
\end{proof}

We end this section with an application of Theorem \ref{th:non-uniqueness}. In particular, we show in Proposition \ref{prop:non-uniqueness single interface} that there exist alternative solutions in the sense above to all monotone and odd offsite solutions from Section \ref{sec:Odd single-interface profiles}, provided that $\ka$ is sufficiently small.

\begin{proposition}
\label{prop:non-uniqueness single interface}
Let $0 < \ka < \ka_{b}$ be given with $\ka_{b}$ as in Lemma \ref{le:ka b}, i.e. $\ka$ satisfies
\begin{align*}
    0 < \ka < \ka_* \quad \text{and} \quad f'(\nu_{\ka}) < 1.
\end{align*}
Moreover, assume that $\epsilon$ is sufficiently small. Then Theorem \ref{th:non-uniqueness} provides alternative stable solutions to the monotone and odd offsite profile from Theorem \ref{th:Uniqueness result}.
\end{proposition}

\begin{proof}
    Let $\ka < \ka_b$ be fixed and $u \in \ell^{\infty}(\Z+\frac12, \R)$ be the monotone and odd steady state in the offsite setting, see Section \ref{sec:Odd single-interface profiles}. The monotonicity of $u$ and unimodality of $f'$ combined with the result from Lemma \ref{le:jump in discrete} yield
    \begin{align*}
        u_{|j|} \geq u_{1/2} \geq \nu_{\ka}, \quad \|f'(u)\|_{\infty} = f'(u_{1/2}) \leq f'(\nu_{\ka}) < 1.
    \end{align*}
    By Lemma \ref{le:bounds for dFu} we thus have $\normdF{u}<1-\delta$ for every $0 < \delta < 1-f'(\nu_{\ka})$. Moreover, using the unimodality and eveness of $a$ we get
    \begin{align*}
        0 \leq v_{1/2} &= \ka \big( a_0 f(u_{1/2}) + a_1 (f(u_{3/2}) + f(u_{-1/2})) + ... + a_R (f(u_{1/2+R}) + f(u_{1/2-R)})) \big) \\
        &\leq \ka \epsilon \big( f(u_{1/2}) + ( f(u_{3/2})-f(u_{1/2})) + ... + (f(u_{1/2+R}) - f(u_{1/2-R}) ) \big)\\
        &= \ka \epsilon f(u_{1/2+R}) \leq \ka \epsilon.
     \end{align*}
     Therefore $\min_{j}|v_j| = v_{1/2} \leq \etakadel$ holds for all sufficiently small $\epsilon$.
\end{proof}

\section{Explicit bifurcation analysis for a piecewise linear function}
\label{sec:Explicit bifurcation analysis for a piecewise linear functions}

In this section, we compute some bifurcation parameters explicitly. For this purpose we consider the special piecewise linear  nonlinearity
\begin{align}
\label{eq:pwl function}
	f_{\delta}(r) = \begin{cases}
	-1, \quad &r \leq -\delta, \\
	\frac{1}{\delta}r, &-\delta <  r < \delta, \\
	1, &r \geq \delta
	\end{cases}
\end{align}
for a fixed parameter $\delta \in (0,1)$. Note that we omitted piecewise linear functions up to now, but the following proposition states that the results from Section \ref{sec:Odd single-interface profiles} still hold for functions of the form \eqref{eq:pwl function}. This is not true for the results of Section \ref{sec:Multi stability in various settings}, e.g. there exists no parameter $\rhou$ with $f'(\rhou) = \frac{1}{1-\ka}$ for any $\ka < \ka_* = 1-\delta$.

\begin{proposition}
All results from Section \ref{sec:Odd single-interface profiles} hold for the nonlinearity $f_{\delta}$.
\end{proposition}

\begin{proof}
$f_{\delta}$ satisfies all assumptions on admissible functions from Assumption \ref{as:function} except the strict convex-concavity. That $f$ is strictly convex-concave instead of non-strictly convex-concave is only used in the proof of Proposition \ref{prop:sub smaller super} to show that the case
\begin{align*}
    \uo = \la \uu, \quad \la \in (0,1)
\end{align*}
yields a contradiction. In particular, we only need the strict inequality
\begin{align}
\label{eq:strict ineq}
\la f(\uu_j) < f(\la \uu_j)
\end{align}
for some $j > 0$. If $\uu_j > \delta$ \eqref{eq:strict ineq} follows by a direct computation. It remains the case $\uu_j \leq \delta$ for all $j > 0$. Then, \begin{align*}
    \uo_{\infty} := \lim_{j\to\infty} \uo_j = \la \lim_{j\to\infty} \uu_j \leq \delta,
\end{align*}
which is a contradiction to $\uo_{\infty} \geq 1$ from Lemma \ref{le:super positive}.
\end{proof}

Furthermore, we restrict our attention to the kernel
\begin{align*}
	a^{(R)}_i := \begin{cases}
	\frac{1}{2R+1}, \quad &|i| \leq R, \\
	0, &|i| > R.
	\end{cases}
\end{align*}

\subsection{One sign change}

Consider the steady state $u \equiv +1$. The goal in this subsection is to understand when a single particle $j_*$ is allowed to switch its sign while the others are still at least $+\delta$, i.e. under which conditions there exists a steady state $u$ with
\begin{align*}
	u_{j_*} < 0 \quad \text{and} \quad u_j > \delta , \, j \neq j_*.
\end{align*}
More generally, when we understand this case we also understand whether or not it is allowed to change the sign of a single particle of the odd solution provided by Theorem \ref{th:Uniqueness result} that has a sufficient distance from the origin. Moreover, we can even allow more than one particle to switch under the condition that they are far away from each other. \\
For the further study let
\begin{align*}
	\hat{\ka} := (1-\delta) \frac{2R+1}{4R} \in (0,1)
\end{align*}
and
\begin{align*}
	N := [j_*-R, j_*-1] \cup [j_*+1, j_*+R], \quad M := \J \setminus \big( N \cup \{j_*\} \big)
\end{align*}
the set of all particles that are influenced by $j_*$ and all other particles, respectively.

\begin{figure*}[h]
\centering
\includegraphics[scale=0.8]{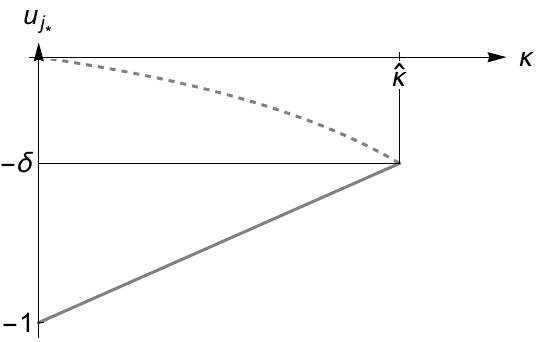}
\caption{Bifurcation diagram for the setting in Proposition \ref{prop:bifurcation single particle}. The dashed and solid lines represent the unstable and stable branches, respectively.}
\label{fig:bifurcation single particle}
\end{figure*}

\begin{proposition}
\label{prop:bifurcation single particle}
Let $0 < \ka < \kah$ and $j_* \in \J$ be fixed. Then there exists a unique solution to the fixed point equation $u = \F(u)$ with
\begin{align*}
    u_{j_*} \in (-1,-\delta), \quad u_j \in (+\delta, +1], \, j\neq j_*,
\end{align*}
which is asymptotically stable. There also exists a unique solution $u$ with
\begin{align*}
    u_{j_*} \in (-\delta,0), \quad u_j \in (+\delta, +1], \, j\neq j_*,
\end{align*}
which is not stable. In particular, these solutions are given by
\begin{align}
\label{eq:single pertubation stable profile}
	u_i = \begin{cases}
	-1 + \ka \frac{4R}{2R+1}, \quad &i = j_*, \\
	1 - \ka \frac{2}{2R+1}, &i \in N, \\
	1, &i \in M,
	\end{cases}
\end{align}
and
\begin{align}
\label{eq:single pertubation unstable profile}
	u_i = \begin{cases}
	\frac{2R \ka \delta}{2R\delta + \delta - 2R - 1 + 2R \ka}, \quad &i = j_*, \\
	1 - \ka \frac{1-f(u_{j_*})}{2R+1}, &i \in N, \\
	1, &i \in M,
	\end{cases}
\end{align}
respectively. \\
For $\ka = \kah$, there exists a unique and unstable solution $u$ with
\begin{align*}
    u_{j_*} \in (-\delta,0), \quad u_j \in (+\delta, +1], \, j\neq j_*,
\end{align*}
namely
\begin{align*}
	u_i = \begin{cases}
	-\delta, \quad &i = j_*, \\
	1 - \frac{1-\delta}{2R}, &i \in N, \\
	1, &i \in M.
	\end{cases}
\end{align*}
For $\ka > \kah$, no solution with $u_{j_*} < 0$ and $u_j > \delta, \, j \neq j_*,$ exists. \\
Therefore, we have a saddle-node bifurcation at the point $(\ka = \kah, u_{j_*} = -\delta)$. The bifurcation diagram is given in Figure \ref{fig:bifurcation single particle}.
\end{proposition}

\begin{proof}
\underline{First solution:} Let $\ka < \kah$. The assumptions
\begin{align}
\label{eq:u for ansatz}
u_{j_*} \in (-1,-\delta) \qquad \text{and} \qquad u_j \in (+\delta, +1], \, j \neq j_*,
\end{align}
imply
\begin{align*}
	f_{\delta}(u_i) = \begin{cases}
	-1, \quad &i = j_*, \\
	+1, \quad &i \neq j.
	\end{cases}
\end{align*}
A direct computation reveals that the only solution of the fixed point equation $u = \F(u)$ under these conditions is the profile from \eqref{eq:single pertubation stable profile}. With
\begin{align*}
	f_{\delta}'(u_i) = 0 \quad \forall |u_i| > \delta
\end{align*}
follows $\normdF{u} = 0$, hence $u$ is asymptotically stable.  \\
\underline{Second solution:} Analogously to the first solution we construct $u$ via the ansatz
\begin{align}
\label{eq:ansatz unstable branch}
	u = \F(u), \qquad f_{\delta}(u_{j_*}) = \frac{u_{j_*}}{\delta}, \qquad f_{\delta}(u_j) = 1, \, j \neq j_*,
\end{align}
and receive \eqref{eq:single pertubation unstable profile}. This solution is unstable due to
\begin{align*}
	\normdF{u} = (1-\ka)f'(u_{j_*}) + \ka \frac{1}{2R+1} f'(u_{j_*}) = \big(1-\frac{2R}{2R+1}{\ka} \big) \frac{1}{\delta} > \frac{1+\delta}{2\delta} > 1.
\end{align*}
\underline{$\ka = \kah$:} The construction of the degenerate solution is analogous, and it is also unstable as a one-sided derivative still shows instability.
\\
\underline{$\ka > \kah$:} Suppose there exists a solution with $u_{j_*} \in [-1, -\delta]$ and $u_j \in [+\delta, +1], \, j \neq j_*$. Following the computations from the first part of this proof we then get $u_{j_*}$ as in \eqref{eq:single pertubation stable profile}. In particular, we have
\begin{align*}
    u_{j_*} = -1+\ka\frac{4R}{2R+1} > -\delta,
\end{align*}
and hence, a contradiction. The same holds for $u_{j_*} \in (-\delta, 0)$.
\end{proof}

\subsection{Multiple sign changes}

Now we want to allow more particles to be negative. There are many possible cases, but we focus on steady states with $n$ entries in $(-1, -\delta)$ that all interact with each other, while all others are in $(+\delta,+1)$.

\begin{proposition}
\label{prop:multiple sign changes}
Let $n \in \{1, ..., R\}$ and let $J = \{j_1, ..., j_n\} \subset \J$ be an index set with $|j_s-j_t| \leq R$ for all $s,t \in \{1,...,n\}$. Then there exists a unique asymptotically stable solution to the fixed point problem $u = \F(u)$ with
\begin{align*}
	&u_i \in [-1, -\delta) \quad \forall \, i \in J, \\
	&u_i \in (+\delta, +1] \quad \, \forall \, i \notin J,
\end{align*}
if and only if
\begin{align*}
	\ka < \kah_n := (1-\delta) \frac{2R+1}{2(2R+1-n)}.
\end{align*}
\end{proposition}

\begin{proof}
First, we notice that the interval conditions imply the equivalence
\begin{align*}
    u_i = \F(u_i) = -1 + 2\ka \frac{2R+1-n}{2R+1} < -\delta \quad \Leftrightarrow \quad \ka < \kah_n
\end{align*}
for every $i \in J$. For $i \notin J$ we then verify
\begin{align*}
	u_i &= \F(u_i) \geq (1-\ka) + \ka \frac{2R+1-n}{2R+1} - \ka \frac{n}{2R+1}  \\
    &= 1- \ka \frac{2n}{2R+1} > 1 - (1-\delta)\frac{n}{2R+1-n} >   \delta,
\end{align*}
where the first inequality is derived from the observation that $u_i$ is influenced by at most $n$ particles with a negative value. Finally, the solution is asymptotically stable with $\normdF{u} = 0$.
\end{proof}

\bibliographystyle{alpha}

\end{document}